\documentclass[11pt,letterpaper]{amsart}
\usepackage[T1]{fontenc}
\usepackage[utf8]{inputenc}
\usepackage{lmodern}
\usepackage[margin=1in]{geometry}
\usepackage{amssymb,mathtools}
\usepackage{microtype,enumitem,xcolor,needspace}
\definecolor{linkblue}{RGB}{25,57,97}
\usepackage[colorlinks=true,linkcolor=linkblue,citecolor=linkblue,urlcolor=linkblue,pdfusetitle]{hyperref}
\usepackage{bookmark}
\newcommand{\R}{\mathbb R}
\newcommand{\C}{\mathbb C}

\DeclareMathOperator{\supp}{supp}

\newtheorem{theorem}{Theorem}[section]
\newtheorem{proposition}[theorem]{Proposition}
\newtheorem{lemma}[theorem]{Lemma}

\theoremstyle{definition}

\theoremstyle{remark}

\numberwithin{equation}{section}
\allowdisplaybreaks[2]
\setlist[enumerate]{itemsep=0.2em,topsep=0.3em}
\setlist[itemize]{itemsep=0.2em,topsep=0.3em}
\title[Parabola Decoupling Inequalities With Constant Loss]{Parabola Decoupling Inequalities With Constant Loss}
\author[Jiahan Du]{Jiahan Du}
\date\today
\hypersetup{pdftitle={Uniform subcritical decoupling for the parabola},
            pdfauthor={Jiahan Du}}
\begin{document}
\begin{abstract}
Let $0<\delta\le 1/2$, and let $f_\theta$ have Fourier supports in
$\delta\times\delta^2$ caps along the parabola. We prove an $\ell^2(L^p)$ decoupling inequality for the parabola in $\R^2$,
with a constant independent of $\delta$ for $2\le p<6$. For
$F=\sum_\theta f_\theta$, the main step is the weak bound
\[
 \sup_{\alpha>0}\alpha^6|\{|F|>\alpha\}|
 \lesssim\left(\sum_\theta\|f_\theta\|_\infty^2\right)^2
          \sum_\theta\|f_\theta\|_2^2,
\]
obtained through wave packet decomposition and a frequency pruning procedure. We also establish an $O(\log \delta^{-1})$ bound for $\ell^2(L^6)$ parabola decoupling from the same weak bound. 
\end{abstract}
\maketitle

\section{Introduction}
\label{s:introduction}

\subsection{Main results}\label{s:main-results}

Write $X=(x,t)\in\R^2$ for physical coordinates and
$\zeta=(\xi,\eta)\in\R^2$ for Fourier coordinates. We use
$e(s)=\exp(2\pi i s)$ and the Fourier transform
\[
 \widehat f(\zeta)=\int_{\R^2}f(X)e(-X\cdot\zeta)\,dX.
\]
The inverse transform is denoted by
$\check g(X)=\int_{\R^2}g(\zeta)e(X\cdot\zeta)\,d\zeta$.
All norms and integrals are over $\R^2$ unless another space is specified.

Fix $L\ge1$ and $A_0>0$. For $0<\delta\leq 1/2$, let
$\mathcal C_{L,A_0}(\delta)$ denote the finite families
$(f_\theta)_{\theta\in\Theta}$ of Schwartz functions with centers
$c_\theta\in[0,1]$ such that
$|c_\theta-c_{\theta'}|\ge\delta$ whenever $\theta\ne\theta'$ and
\begin{equation}\label{s:cap-class}
 \supp\widehat f_\theta\subset
 \{(\xi,\eta):|\xi-c_\theta|\le L\delta,
                     \ |\eta-\xi^2|\le A_0\delta^2\}.
\end{equation}

\begin{theorem}\label{thm:decoupling}
For every $2\le p<6$ and every family in
$\mathcal C_{L,A_0}(\delta)$,
\begin{equation}\label{s:decoupling}
 \left\|\sum_{\theta\in\Theta}f_\theta\right\|_p
 \le C_{p,L,A_0}
       \left(\sum_{\theta\in\Theta}\|f_\theta\|_p^2\right)^{1/2}.
\end{equation}
If instead $p=6$, we have 
\begin{equation}\label{s:decoupling-endpoint}
 \left\|\sum_{\theta\in\Theta}f_\theta\right\|_6
 \le C_{L,A_0} \log \delta^{-1}
       \left(\sum_{\theta\in\Theta}\|f_\theta\|_6^2\right)^{1/2}.
\end{equation}
The constants $C_{p,L,A_0}$ and $C_{L,A_0}$ are independent of $\delta$, the set $\Theta$, and the functions $f_\theta$.
\end{theorem}

The case $p=2$ follows trivially from Plancherel's theorem, so from now on we shall assume $p>2$. The estimate used to prove Theorem~\ref{thm:decoupling} separates the
supremum of each summand from its $L^2$ norm. Define
\begin{equation}\label{p:budgets}
 F=\sum_{\theta\in\Theta}f_\theta,\qquad
 U^2=\sum_{\theta\in\Theta}\|f_\theta\|_\infty^2,\qquad
 E=\sum_{\theta\in\Theta}\|f_\theta\|_2^2.
\end{equation}
For $1\le q<\infty$, we use the weak norm
\[
 \|g\|_{q,\infty}
 =\sup_{\alpha>0}\alpha\,|\{X:|g(X)|>\alpha\}|^{1/q}.
\]

\begin{theorem}\label{thm:mixed}
Every family in $\mathcal C_{L,A_0}(\delta)$ satisfies
\begin{equation}\label{s:mixed}
 |\{X:|F(X)|>\alpha\}|
 \le C_{L,A_0}\alpha^{-6}U^4E
 \qquad(\alpha>0).
\end{equation}
Equivalently,
$\|F\|_{6,\infty}\le C_{L,A_0}U^{2/3}E^{1/6}$.
\end{theorem}

\subsection{Related work}

Bourgain and Demeter~\cite{BD} proved the 
$\ell^2 L^p$ decoupling inequality with a $\delta^{-\epsilon}$ loss for arbitrary $\epsilon>0$; see also their study
guide~\cite{BDGuide}. Li~\cite[Theorem~1.1]{LiEffective} obtained an improvement over $\delta^{-\epsilon}$ by carefully tracking the losses in Bourgain and Demeter's proof.  

Later, Guth, Maldague, and Wang~\cite{GMW} introduced a high--low
argument that yields a $(\log \delta^{-1})^C$ loss at the endpoint
$p=6$ for some $C>0$ large. They also introduced the pruning method and the use of Gaussian partition of unity.

Deng, Fan, Guo, Guo, and Luo~\cite{DFGGL} subsequently proved a discrete Strichartz inequality with sharp losses for $2\leq p\leq 6$, and Li and Yung~\cite{LY} obtained a similar result over $p$-adic fields.

Our proof combines pruning ideas from~\cite{GMW} with
a telescoping argument inspired by~\cite{LY}.

\subsection{Notation and constants}

We write
\begin{equation}\label{s:operators}
 D_x=(2\pi i)^{-1}\partial_x,\qquad
 D_t=(2\pi i)^{-1}\partial_t,\qquad
 D=(D_x,D_t),\qquad N=D_t-D_x^2.
\end{equation}
If $a\in \mathbb R$, we define 
\[
\mathcal N_a=D_t-2aD_x+a^2.
\]

If $A\lesssim B$, we mean there exists a constant $C>0$ depending only on fixed choices, such that $A\leq CB$. Similar for $A\gtrsim B$.

\section*{Acknowledgment}
The proof was obtained using ChatGPT 6 Pro.

\section{A repeated pruning construction}
\label{s:pruning}

\subsection{Wave packet decomposition}

Fix a real, nonnegative function
$\rho\in C_c^\infty(B(0,1))$ with $\|\rho\|_2=1$. For
$0<r\le1$ and $q\in\R^2$, define the self adjoint operator $P_{r,q}: L^2(\mathbb{R}^2_X)\rightarrow L^2(\mathbb{R}^2_X)$ by
\begin{equation}\label{s:round-window}
 \widehat{P_{r,q}f}(\zeta)
 =\rho((\zeta-q)/r)\widehat f(\zeta),\qquad f\in L^2(\R^2).
\end{equation}
Roughly speaking, $P_{r,q}f$ is the Fourier projection of $f$ onto the ball $B(q,r)$. We can therefore define the linear operator $
T_r:L^2(\mathbb R_X^2)\longrightarrow
L^2(\mathbb R_q^2\times\mathbb R_Y^2)$ by 
\begin{equation}\label{s:round-frame}
 (T_rf)(q,Y)=r^{-1}(P_{r,q}f)(Y),
 \qquad (q,Y)\in\R^2\times\R^2.
\end{equation}
For each fixed $r$, the operator $T_r$ therefore maps functions on
$\R^2$ to functions on $\R^2_q\times\R^2_Y$.

For the kernel calculations below, we also express these values as inner
products. Define $\psi_{r,q,Y}: \mathbb{R}^2\rightarrow\mathbb{C}$ by
\[
 \widehat\psi_{r,q,Y}(\zeta)
 =r^{-1}\rho((\zeta-q)/r)e(-Y\cdot\zeta).
\]
Fourier inversion gives
\begin{equation}\label{s:round-atom}
 \psi_{r,q,Y}(X)=r\,e(q\cdot(X-Y))\check\rho(r(X-Y)).
\end{equation}
Thus $\psi_{r,q,Y}$ decays rapidly when $r|X-Y|$ is large. The normalization factor
$r^{-1}$ in its Fourier definition gives
$\|\psi_{r,q,Y}\|_2=1$.
Since $\rho$ is real, Plancherel gives
$(T_rf)(q,Y)=\langle  f,\psi_{r,q,Y}\rangle$. Intuitively, $\psi_{r,q,Y}$ is a function that has frequency concentrated near $q$ and with physical space support near $Y$; $(T_rf)(q,Y)$ therefore measures the contribution of $f$ at frequency $q$ and location $Y$. 

We also introduce the adjoint $T_r^*:L^2(dq\,dY)\to L^2(\R^2_X)$.
Using Plancherel in $Y$, we obtain
\begin{equation}\label{s:parseval}
(T_r^*h)(X)
=r^{-1}\int_{\mathbb R^2}
\bigl[P_{r,q}(h(q,\cdot))\bigr](X)\,dq.
\end{equation}
where the integral is understood to converge in $L^2(\mathbb R_X^2)$. A direct calculation then gives $T_r^\ast T_r=I$. 

Later in the proof we shall introduce a pruning argument. We do this using a smooth truncation, so that the resulting function remains differentiable.
Choose a nondecreasing smooth
$\sigma:[0,\infty)\to[0,1]$ that is zero on $[0,1]$ and one on $[2,\infty)$.
For $\lambda>0$ and $z\in\C$, let $S_\lambda(z)$ and $R_\lambda(z)$ be defined by:
\[
 S_\lambda(z)=\bigl(1-\sigma(|z|/\lambda)^4\bigr)z,
 \qquad R_\lambda(z)=z-S_\lambda(z)=\sigma(|z|/\lambda)^4z.
\]
The map $S_\lambda$ is the identity on $|z|\le\lambda$ and vanishes on
$|z|\ge2\lambda$.

\subsection{The single pruning step}

Before we formally discuss the pruning procedure, we need some preparations. Let $\Gamma\ge1$ be a constant to be chosen in the proof of
Lemma~\ref{s:one-deletion}. For $0<r\le1$, define
\begin{equation}\label{s:weight}
 W_r(X)=\frac{3r^2}{\pi\Gamma^2}
             \left(1+\frac{r^2|X|^2}{\Gamma^2}\right)^{-4}.
\end{equation}
This function is positive everywhere, $\int W_r(X)=1$, and it has polynomial decrease in $|X|$ as $|X|\rightarrow\infty$. Thus taking $\Gamma$ large will make $W_r(X)$ roughly a constant at scale $O(r^{-1})$. We use it to define the average
\begin{equation}\label{s:local-density}
 H_r(f)(X)=\iint |(T_rf)(q,Y)|^2W_r(X-Y)\,dq\,dY,
 \qquad f\in L^2(\R^2).
\end{equation}
Then $H_r(f)\ge0$ and $\int H_r(f)=\|f\|_2^2$ by Fubini's theorem. We can also express $H_r$ as a convolution operator. For $f\in L^2(\mathbb{R}^2)$, Plancherel in $q$ gives
\begin{equation*}
    \int |(T_r f)(q,Y)|^2\,dq=r^2\int |\check\rho(r(Y-Z))|^2 |f(Z)|^2\,dZ.  
\end{equation*}

Substituting the equation above into Equation \ref{s:local-density} gives 
\begin{equation}
    H_r(f)(X)=(\kappa_r\ast |f|^2)(X)
\end{equation}
where $\kappa_r$ is another convolution itself given by
\begin{equation*}
\kappa_r(X)=r^2\kappa(rX),
\qquad
\kappa=W_1*|\check\rho|^2.
\end{equation*}

We also need to introduce $\mathcal P=T_rT_r^\ast: L^2(dq\,dY)\rightarrow L^2(dq\,dY)$, the orthogonal projection onto the range of $T_r$. We shall need the fact that $\mathcal P$ is bounded in weighted $L^1$ norm. We have
\begin{equation}
\iint|\mathcal Ph(q,Y)|W_r(X-Y)\,dq\,dY
\lesssim
\iint|h(q,Y)|W_r(X-Y)\,dq\,dY.
\end{equation}

To see why, first notice that 
\begin{equation*}
(\mathcal Ph)(q,Y)
=r^{-2}\int
(P_{r,q}P_{r,q'}h(q',\cdot))(Y)\,dq'.
\end{equation*}

Using $\mathcal F_Y$ to denote Fourier transform on the $Y$ variable, we obtain 
\[
\mathcal F_Y\big[{P_{r,q}P_{r,q'}(h(q',\cdot))}\big](\zeta)
=
\rho\left(\frac{\zeta-q}{r}\right)
\rho\left(\frac{\zeta-q'}{r}\right)
\mathcal F_Y[h(q',\cdot)](\zeta).
\]

Therefore, by Fourier inversion,
\[
(P_{r,q}P_{r,q'}h(q',\cdot))(Y)
=
\int_{\mathbb R^2}
h(q',Y')
\left[
\int_{\mathbb R^2}
e^{2\pi i(Y-Y')\cdot\zeta}
\rho\left(\frac{\zeta-q}{r}\right)
\rho\left(\frac{\zeta-q'}{r}\right)
\,d\zeta
\right]dY'.
\]

Since $\rho$ is compactly supported, $P_{r, q} P_{r,q'}=0$ if $|q-q'|>2r$. Furthermore, for each $N\in\mathbb{Z}^+$, we have 
\[
|\mathcal Ph(q,Y)|
\lesssim_N
\iint_{|q-q'|\le2r}
\frac{|h(q',Y')|}
{(1+r|Y-Y'|)^N}\,dq'\,dY'.
\]

On the other hand, directly from definition we have 
\begin{equation}\label{spatial}
    W_r(X-Y)\lesssim W_r(X-Y')(1+r|Y-Y'|)^8.
\end{equation}

Collecting what we have so far, we obtain for $N$ large enough, 
\begin{align*}
    \iint |\mathcal P h(q,Y)| W_r(X-Y)\,dq\,dY &\lesssim_N \iint _{|q-q'|\leq 2r} \frac{|h(q',Y')|}{(1+r|Y-Y'|)^{N-8}} W_r(X-Y')\,dq'\,dY'\,dq\,dY \\
    &\lesssim \iint |h(q',Y')|W_r(X-Y')\,dq'\,dY'.
\end{align*}

We now introduce the actual pruning procedure. For one pruning step, let $f$ be Schwartz and let $\lambda>0$; the pruning of $f$ is defined as 
\begin{equation}\label{s:one-step}
 \begin{aligned}
 g&=T_r^*S_{\lambda/r}(T_rf)
   =r^{-2}\int P_{r,q}\bigl(S_\lambda(P_{r,q}f)\bigr)\,dq.
 \end{aligned}
\end{equation}
The last equality uses $S_{\lambda/r}(r^{-1}z)=r^{-1}S_\lambda(z)$. We also define
$$A(X)=\iint \big(|(T_rf)|^2-|S_{\lambda/r}(T_rf)|^2\big)W_r(X-Y)\,dq\,dY\geq 0.$$
The following lemma is the key result that allows us to control the behavior under pruning.

\begin{lemma}\label{s:one-deletion}
There are constants $\Gamma\ge1$ and $c_0,C>0$ such that for $0<r\le1$,
\begin{equation}\label{s:one-deletion-local}
 c_0A\le H_r(f)-H_r(g)\le CA,\qquad
 |f-g|\le C\lambda^{-1}A.
\end{equation}
\end{lemma}

\begin{proof}
From definition, we write
\begin{align*}
    H_r(f)(X)-H_r(g)(X) = A(X)+I(X)
\end{align*}
where 
\begin{equation*}
    I(X)= \iint \big(|S_{\lambda/r}(T_rf)|^2-|T_rg|^2\big)(q,Y)W_r(X-Y)\,dq\,dY. 
\end{equation*}

To prove Equation \ref{s:one-deletion-local}, we only need to show the existence of a constant $C>0$, independent of $\Gamma$ such that
\begin{equation}
    -\frac{C}{\Gamma}A(X)\leq I(X) \leq CA(X).
\end{equation}

The upper bound is straightforward,
\[
\begin{aligned}
I(X)
&\leq \frac{4\lambda}{r}
\iint|S_{\lambda/r}(T_rf)-T_rg|(q,Y)W_r(X-Y)\,dq\,dY\\
&\lesssim\frac{\lambda}{r}
\iint|R_{\lambda/r}(T_rf)(q,Y)|W_r(X-Y)\,dq\,dY\\
&\le A(X).
\end{aligned}
\]
Here the first inequality is because for every two $a,b\in\mathbb C$, we have $|a|^2-|b|^2\leq 2|a|\cdot|b-a|$ and $|S_{\lambda/r}(z)|\leq 2\lambda/r$ for $z\in\mathbb C$. The second inequality is because 
\begin{equation*}
    S_{\lambda/r}(T_rf)-T_rg=(I-\mathcal P)S_{\lambda/r}(T_r f)=-(I-\mathcal P)R_{\lambda/r}(T_rf) 
\end{equation*}
as $\mathcal P$ is bounded in the weighted $L^1$ norm. The last inequality is due to the easy to check inequality that $\frac{\lambda}{r}|R_{\lambda/r}(z)|\leq |z|^2-|S_{\lambda/r}(z)|^2$ for all $z\in\mathbb {C}$.

Next, we establish the lower bound on $I(X)$. Expanding gives
\[
\begin{aligned}
I(X)
={}&\iint |S_{\lambda/r}(T_rf)-T_rg|^2
W_r(X-Y)\,dq\,dY\\
&+2\operatorname{Re}\iint
T_rg\,\overline{S_{\lambda/r}(T_rf)-T_rg}
W_r(X-Y)\,dq\,dY.
\end{aligned}
\]
The first integral is nonnegative, so we only need
to lower bound the second.

Recall that $T_rg=\mathcal P S_{\lambda/r}(T_rf)$.
Since $\mathcal P$ is an orthogonal projection,
\[
\mathcal P(S_{\lambda/r}(T_rf)-T_rg)=0.
\]
By self-adjointness,
\[
\begin{aligned}
&\iint T_rg\,
\overline{S_{\lambda/r}(T_rf)-T_rg}
W_r(X-Y)\,dq\,dY\\
&\quad=
\left\langle
S_{\lambda/r}(T_rf),
\mathcal P\left(
W_r(X-\cdot)
[S_{\lambda/r}(T_rf)-T_rg]
\right)
\right\rangle.
\end{aligned}
\]

We claim that, whenever $\mathcal Ph=0$,
\[
\iint|\mathcal P(W_r(X-\cdot)h)(q,Y)|\,dq\,dY
\lesssim
\Gamma^{-1}\iint|h(q,Y)|W_r(X-Y)\,dq\,dY.
\]
Indeed, using $\mathcal Ph=0$ and the integral
representation of $\mathcal P$, we obtain
\[
\begin{aligned}
&|\mathcal P(W_r(X-\cdot)h)(q,Y)|\\
&\quad\lesssim_N
\iint_{|q-q'|\le2r}
\frac{|W_r(X-Y')-W_r(X-Y)|\,|h(q',Y')|}
{(1+r|Y-Y'|)^N}\,dq'\,dY'.
\end{aligned}
\]
On the other hand, the definition of $W_r$ gives
\[
\begin{aligned}
|W_r(X-Y')-W_r(X-Y)|
\lesssim{}&
\Gamma^{-1}r|Y-Y'|\\
&\times(1+r|Y-Y'|)^8W_r(X-Y').
\end{aligned}
\]
Choosing $N$ sufficiently large, integrating in $q,Y$, and applying
Fubini proves the claim.

Applying this estimate with
$h=S_{\lambda/r}(T_rf)-T_rg$, and using
$|S_{\lambda/r}(T_rf)|\le2\lambda/r$, gives
\[
\begin{aligned}
&\left|\iint T_rg\,
\overline{S_{\lambda/r}(T_rf)-T_rg}
W_r(X-Y)\,dq\,dY\right|\\
&\quad\lesssim
\frac{\lambda}{r\Gamma}
\iint|S_{\lambda/r}(T_rf)-T_rg|
W_r(X-Y)\,dq\,dY\\
&\quad\lesssim\Gamma^{-1}A(X),
\end{aligned}
\]
where the last inequality follows from the weighted
$L^1$ estimate already used in the upper bound.

Consequently,
\[
I(X)\ge-C\Gamma^{-1}A(X).
\]
Since $H_r(f)-H_r(g)=A+I$, choosing $\Gamma$
sufficiently large gives
\[
H_r(f)(X)-H_r(g)(X)\ge\frac12 A(X).
\]
This proves the lower bound. 
Finally, recall 
\[
f-g=T_r^*R_{\lambda/r}(T_rf).
\]
By the rapid decay of $\check\rho$ and the definition
of $W_r$, with $\Gamma$ now fixed,
\[
|\psi_{r,q,Y}(X)|
\lesssim r^{-1}W_r(X-Y).
\]
Consequently,
\[
\begin{aligned}
|f(X)-g(X)|
&\le\iint |R_{\lambda/r}(T_rf)(q,Y)|
|\psi_{r,q,Y}(X)|\,dq\,dY\\
&\lesssim r^{-1}\iint
|R_{\lambda/r}(T_rf)(q,Y)|
W_r(X-Y)\,dq\,dY\\
&\lesssim\lambda^{-1}A(X),
\end{aligned}
\]
where the second inequality follows from the fact that $
|\psi_{r,q,Y}(X)|=r|\check\rho(r(X-Y))|$ is Schwartz while $W_r$ has polynomial decay, and the last inequality follows from the fact that \[
\frac{\lambda}{r}|R_{\lambda/r}(z)|
\le |z|^2-|S_{\lambda/r}(z)|^2.
\] for any $z\in\mathbb C$. 
 
\end{proof}

We fix a $\Gamma>0$ sufficiently large as in Lemma \ref{s:one-deletion} for the remainder of the proof. 

\subsection{Multiscale pruning}\label{multiprune}
In this subsection, we apply the single step pruning procedure at different scales. Fix $R_0,A_0>0$, $L\ge1$, $0<\delta\le1$, and
$\lambda>0$. Let $(f_\theta)_\theta$ be a finite
Schwartz family with $\delta$ separated centers
$c_\theta\in[-R_0,R_0]$ satisfying
\begin{equation}\label{s:pruning-inputs}
\supp\widehat f_\theta
\subset
\left\{
|\xi-c_\theta|\le L\delta,\quad
|\eta-\xi^2|\le A_0\delta^2
\right\},
\qquad
\|f_\theta\|_\infty\le\lambda.
\end{equation}
Set $h_0=\sum_\theta f_\theta$, and choose $E>0$ such
that
\begin{equation}\label{E}
\|h_0\|_2^2\le E,
\qquad
\sum_\theta\|f_\theta\|_2^2\le E.
\end{equation}

Let $K\ge2$ be an integer, and define
$r_j=K^j\delta$, $0\le j\le J$, where
$K^J\delta\le1$. The value of $K$ will be fixed
in Theorem~\ref{thm:s-normal}. Starting with $h_0$, we define the pruning sequence
$h_1,\ldots,h_J$ recursively by
\begin{equation}\label{s:pruning-sequence}
h_j=T_{r_j}^*S_{\lambda/r_j}(T_{r_j}h_{j-1}),
\qquad 1\le j\le J.
\end{equation}

Directly from definition, we can calculate:
\[
\operatorname{supp}\widehat h_j
\subset
\operatorname{supp}\widehat h_{j-1}
+\overline{B(0,2r_j)}.
\]

A simple induction then gives
\[
\operatorname{supp}\widehat h_j
\subset
\operatorname{supp}\widehat h_0
+\overline{B(0,4r_j)}.
\]

This implies that there exists a constant $A_\ast$ independent of $j,\delta$ or $K$ such that \begin{equation}\label{h}
    \operatorname{supp}\widehat h_j\subset\left\{(\xi,\eta)\in\mathbb R^2: \quad
|\eta-\xi^2|\le A_*r_j
\right\}.
\end{equation}

For later use, write
\[
F_{j,q}=P_{r_j,q}h_{j-1}.
\]

Equivalently,
\[
h_j=r_j^{-2}\int_{\mathbb R^2}
P_{r_j,q}S_\lambda(F_{j,q})\,dq.
\]

We record the function removed at stage $j$: $v_j=h_{j-1}-h_j$ and define 
\begin{equation}\label{s:pruning-loss}
\begin{aligned}
V_j&=\iint r_j^{-2}\left(
|F_{j,q}(Y)|^2
-|S_\lambda(F_{j,q}(Y))|^2
\right)\,dq\,dY.
\end{aligned}
\end{equation}

We now partition the integrals according to the first coordinate of $q=(q_1,q_2)$ by setting, for each $k\in\mathbb Z$,
\[
I_{j,k}=[kr_j,(k+1)r_j),
\qquad c_{j,k}=(k+1/2)r_j.
\]
Define
\begin{equation}\label{s:stage-pieces}
\begin{aligned}
f_{j,k}
&=r_j^{-2}\int_{q_1\in I_{j,k}}
P_{r_j,q}F_{j,q}\,dq,\\
g_{j,k}
&=r_j^{-2}\int_{q_1\in I_{j,k}}
P_{r_j,q}S_\lambda(F_{j,q})\,dq,\\
v_{j,k}&=f_{j,k}-g_{j,k}.
\end{aligned}
\end{equation}
Hence
\[
h_{j-1}=\sum_k f_{j,k},
\qquad
h_j=\sum_k g_{j,k},
\qquad
v_j=\sum_k v_{j,k}.
\]
The three families are the frequency pieces
before pruning, after pruning, and removed
during pruning, respectively. 
We record some basic properties of these functions.
For every $1\le j\le J$ and $k\in\mathbb Z$, the Fourier supports of $f_{j,k}, g_{j,k}$ and $v_{j,k}$ are contained in 
\[
\begin{aligned}
\left\{(\xi,\eta)\in\mathbb R^2:
|\xi-c_{j,k}|\le2r_j,\quad
|\eta-\xi^2|\le A_*r_j
\right\}.
\end{aligned}
\]

We also note that $f_{j,k}$ is obtained from
$h_{j-1}$ by a smooth Fourier multiplier in $\xi$.
For $r>0$, define
\[
Q_{r,k}(\xi)
=
\int_k^{k+1}\int_{\mathbb R}
\rho\left(\frac{\xi}{r}-u,v\right)^2\,dv\,du.
\]
Then
\begin{equation}\label{s:positive-partition}
\widehat f_{j,k}(\xi,\eta)
=
Q_{r_j,k}(\xi)\widehat h_{j-1}(\xi,\eta),
\qquad
\sum_{k\in\mathbb Z}Q_{r,k}(\xi)=1.
\end{equation}
Since $0\le Q_{r,k}\le1$, Plancherel gives
\begin{equation}\label{cos}
\sum_k\|f_{j,k}\|_2^2
\le\|h_{j-1}\|_2^2.
\end{equation}

We first collect some elementary estimates. 

\begin{lemma}[Basic pruning estimates]
\label{lem:s-basic-pieces}
For every $1\le j\le J$ and $k\in\mathbb Z$,
\begin{equation}\label{s:piece-budgets}
\begin{aligned}
\|g_{j,k}\|_\infty&\lesssim\lambda,\\
\sup_q\|F_{j,q}\|_\infty&\lesssim K\lambda,\\
\sum_k\|v_{j,k}\|_1&\lesssim\lambda^{-1}V_j.
\end{aligned}
\end{equation}
Moreover,
\begin{equation}\label{s:energy-budget}
\sum_{j=1}^J V_j\le E,
\end{equation}
and
\begin{equation}\label{s:initial-density}
\|H_\delta(h_0)\|_\infty
\lesssim\sum_\theta\|f_\theta\|_\infty^2.
\end{equation}
\end{lemma}

\begin{proof}
We first bound $g_{j,k}$. If $F_{j,q}\ne0$, Equation \ref{h} established above give
\[
|q_2-q_1^2|\lesssim r_j.
\]

Since $|S_\lambda(z)|\le2\lambda$, for any $z\in \mathbb C$ and any Schwartz function $f$ we have
\[
\begin{aligned}
\|P_{r_j,q}f\|_\infty
&\le \left\|r_j^2e(q\cdot X)\check\rho(r_jX)\right\|_{L^1_X}
\|f\|_\infty\\
&\lesssim ||f||_\infty.
\end{aligned}
\]

Hence
\[
\begin{aligned}
\|g_{j,k}\|_\infty
&\lesssim \frac{\lambda}{r_j^2}
\int_{I_{j,k}}\int_{|q_2-q_1^2|\le Cr_j}
dq_2\,dq_1\\
&\lesssim\lambda.
\end{aligned}
\]

Next, for $j\ge2$, recall that
$h_{j-1}=\sum_k g_{j-1,k}$. The ball $B(q,r_j)$
intersects the Fourier supports of only $O(K)$ number of
of $g_{j-1,k}$. Therefore,
\[
\|F_{j,q}\|_\infty
=\|P_{r_j,q}h_{j-1}\|_\infty
\lesssim K\lambda.
\]
For $j=1$, the same argument uses the original
functions $f_\theta$, of which only $O(K+L)$
contribute.

For $v_{j,k}$, recall that
\[
v_{j,k}
=r_j^{-2}\int_{q_1\in I_{j,k}}
P_{r_j,q}R_\lambda(F_{j,q})\,dq.
\]
The $L^1$ boundedness of $P_{r_j,q}$ and the inequality
\[
\lambda|R_\lambda(z)|
\le |z|^2-|S_\lambda(z)|^2
\]
give
\[
\begin{aligned}
\sum_k\|v_{j,k}\|_1
&\lesssim r_j^{-2}\iint
|R_\lambda(F_{j,q}(Y))|\,dq\,dY\\
&\lesssim\lambda^{-1}V_j.
\end{aligned}
\]

Since $T_{r_j}$ is an isometry and therefore $T_{r_j}^*$
is a contraction,
\[
\begin{aligned}
\|h_j\|_2^2
&\le\|S_{\lambda/r_j}(T_{r_j}h_{j-1})\|_2^2\\
&=\|h_{j-1}\|_2^2-V_j.
\end{aligned}
\]
Summing over $j$ proves \eqref{s:energy-budget}.

Finally, for each fixed $q$, at most $O(1)$
of the functions $P_{\delta,q}f_\theta$ over different $\theta$ are
nonzero, since their centers are $\delta$
separated. By Cauchy--Schwarz,
\[
|T_\delta h_0(q,Y)|^2
\lesssim
\sum_\theta|T_\delta f_\theta(q,Y)|^2.
\]
Integrating against $W_\delta(X-Y)$ and recall
$H_\delta(f_\theta)=\kappa_\delta*|f_\theta|^2$, where
$\kappa_\delta\ge0$ and $\int\kappa_\delta=1$,
gives
\[
\|H_\delta(h_0)\|_\infty
\lesssim\sum_\theta \|H_\delta(f_\theta)\|
\lesssim\sum_\theta\|f_\theta\|_\infty^2.
\]
\end{proof}

We end with the main result of the subsection.

\begin{proposition}\label{prop:s-pruning}
For $1\le j\le J$, define
\begin{equation}\label{s:decrements}
C_j=H_{r_j}(h_{j-1})-H_{r_j}(h_j)
\end{equation}
and
\begin{equation}\label{s:remembered-density}
M_0=H_\delta(h_0),\qquad
M_j=H_{r_j}(h_j)+\sum_{b=1}^j C_b.
\end{equation}
Then $C_j\ge0$, $M_j\ge0$, and
\begin{equation}\label{s:density-increments}
\begin{aligned}
M_j-M_{j-1}
&=H_{r_j}(h_{j-1})-H_{r_{j-1}}(h_{j-1}),\\
|h_0-h_j|&\lesssim\lambda^{-1}M_j.
\end{aligned}
\end{equation}
\end{proposition}

\begin{proof}
Applying Lemma~\ref{s:one-deletion} at scale $r_j$
gives
\[
C_j\ge0,\qquad
|v_j|\lesssim\lambda^{-1}C_j.
\]
Thus $M_j\ge0$, and
\[
|h_0-h_j|
\le\sum_{b=1}^j|v_b|
\lesssim\lambda^{-1}\sum_{b=1}^jC_b
\le\lambda^{-1}M_j.
\]
Finally, substituting the definition of $C_j$
into $M_j-M_{j-1}$ gives
\[
M_j-M_{j-1}
=H_{r_j}(h_{j-1})-H_{r_{j-1}}(h_{j-1}).
\]
\end{proof}

\subsection{Derivative bounds}

We now observe that before the pruning procedure, each $f_\theta$ has Fourier support satisfying
$|\eta-\xi^2|\lesssim\delta^2$. But after pruning at
scale $r_j$, the preceding subsection only guarantees
$|\eta-\xi^2|\lesssim r_j$, which is much worse than
$r_j^2$. This matters because Section~\ref{s:variance}
exploits the algebraic structure of the parabola. We
want our functions to behave as though their Fourier
transforms are concentrated within $O(r_j^2)$ of the
parabola, not merely $O(r_j)$. The idea is to measure
this concentration using derivatives instead. Recall $N=D_t-D_x^2$, and applying $N$ measures how far the Fourier transform
lies from the parabola. If all we knew were the Fourier
support estimate from the preceding subsection, we
would only obtain
\[
\|N^m h_j\|_2\lesssim r_j^m\|h_j\|_2.
\]
We will prove much stronger estimates. In particular,
for $m=1,2$,
\[
\|N^m v_j\|_2^2\lesssim_K r_j^{4m}V_j,
\qquad
\sum_{j=1}^J r_j^{-4m}\|N^m h_{j-1}\|_2^2
\lesssim_K E.
\]
Thus, although pruning enlarges the Fourier support, we can still control how much of the Fourier mass lies away from the parabola. Before we state the theorem, recall that $j=0$ corresponds to the initial family
$(f_\theta)_\theta$ at scale $r_0=\delta$, while the
functions $f_{j,k},g_{j,k},v_{j,k}$ are defined only
for the pruning stages $1\le j\le J$.

\begin{theorem}\label{thm:s-normal}
There exists a sufficiently large integer
$K=K(R_0,L,A_0,\rho,\sigma)$, independent of
$\delta,\lambda,J,E$ and the family $(c_\theta,f_\theta)_\theta$,
such that the following estimates hold.
For $1\le j\le J$, $k\in\mathbb Z$, $0\leq m\leq 4$, and
$w_{j,k}\in\{f_{j,k},g_{j,k},v_{j,k}\}$,
\begin{equation}\label{s:normal-amplitudes}
\|\mathcal N_{c_{j,k}}^m w_{j,k}\|_\infty
+\|N^m w_{j,k}\|_\infty
\lesssim \lambda r_j^{2m}.
\end{equation}
Moreover, for $0\leq m\leq 2$,
\begin{equation}\label{s:removed-normal}
\|N^m v_j\|_2^2
+\sum_k\|N^m v_{j,k}\|_2^2
\lesssim r_j^{4m}V_j.
\end{equation}
\end{theorem}

\begin{proof}
We first establish \eqref{s:normal-amplitudes} for $m=0$.
By \eqref{s:piece-budgets}, we have
\[
\|g_{j,k}\|_\infty\lesssim\lambda,
\qquad
\sup_q\|F_{j,q}\|_\infty\lesssim K\lambda.
\]
Recall from \eqref{s:stage-pieces} that
\[
f_{j,k}
=r_j^{-2}\int_{q_1\in I_{j,k}}
P_{r_j,q}F_{j,q}\,dq.
\]
Since $F_{j,q}\ne0$ only if $|q_2-q_1^2|\lesssim r_j$,
and since $P_{r_j,q}$ is uniformly bounded on $L^\infty$,
we obtain
\[
\begin{aligned}
\|f_{j,k}\|_\infty
&\lesssim r_j^{-2}
\int_{I_{j,k}}\int_{|q_2-q_1^2|\lesssim r_j}
\|F_{j,q}\|_\infty\,dq_2\,dq_1\\
&\lesssim r_j^{-2}\cdot r_j^2\cdot K\lambda\\
&=K\lambda.
\end{aligned}
\]
Finally, since $v_{j,k}=f_{j,k}-g_{j,k}$,
\[
\|v_{j,k}\|_\infty
\le\|f_{j,k}\|_\infty+\|g_{j,k}\|_\infty
\lesssim K\lambda.
\]
This proves \eqref{s:normal-amplitudes} for $m=0$,
with an implicit constant depending on $K$.
For $m=1,2,3,4$, we proceed by induction on $j$.

A direct calculation shows that for $a,c\in\mathbb R$, we have
\begin{equation}\label{s:normal-identities}
\mathcal N_a
=\mathcal N_c+2(c-a)(D_x-c)+(c-a)^2,
\qquad
N=\mathcal N_a-(D_x-a)^2.
\end{equation}
Define
\[
A_{m,j}
=\frac{\sup_k\|\mathcal N_{c_{j,k}}^m g_{j,k}\|_\infty}
{\lambda r_j^{2m}}
\quad(j\ge1),
\qquad
A_{m,0}
=\frac{\sup_\theta\|\mathcal N_{c_\theta}^m f_\theta\|_\infty}
{\lambda\delta^{2m}}.
\]

We first consider the case $j=0$. By
\eqref{s:pruning-inputs}, if
$(\xi,\eta)\in \supp\widehat f_\theta$, then
\[
|\eta-2c_\theta\xi+c_\theta^2|
\le |\eta-\xi^2|+|\xi-c_\theta|^2
\le (A_0+L^2)\delta^2.
\]
Under the change of coordinates
\[
(\xi',\eta')
=(\xi-c_\theta,\eta-2c_\theta\xi+c_\theta^2),
\]
applying $\mathcal N_{c_\theta}^m$ amounts to
multiplying the Fourier transform by $(\eta')^m$.
Applying the one-dimensional Bernstein inequality
in the corresponding physical coordinate, we obtain
\[
\|\mathcal N_{c_\theta}^m f_\theta\|_\infty
\lesssim \delta^{2m}\|f_\theta\|_\infty
\lesssim \lambda\delta^{2m}.
\]
Hence $A_{m,0}\lesssim1$, with an implicit constant
independent of $K$.

Now suppose $j\ge2$. Fix $q\in\mathbb R^2$ and consider
all $k\in\mathbb Z$ for which
$P_{r_j,q}g_{j-1,k}\neq0$. Then
$|q_1-c_{j-1,k}|\lesssim r_j$.
Since $|\xi-c_{j-1,k}|\le2r_{j-1}$ on
$\operatorname{supp}\widehat g_{j-1,k}$,
Bernstein's inequality gives
\[
\|(D_x-c_{j-1,k})^\ell
\mathcal N_{c_{j-1,k}}^m g_{j-1,k}\|_\infty
\lesssim r_{j-1}^\ell
\|\mathcal N_{c_{j-1,k}}^m g_{j-1,k}\|_\infty.
\]
Taking the $m$-th power of the first identity in
\eqref{s:normal-identities} and applying the preceding
inequality, we obtain
\[
\begin{aligned}
\|\mathcal N_{q_1}^m g_{j-1,k}\|_\infty
&\lesssim
\sum_{\ell=0}^m
(r_jr_{j-1}+r_j^2)^{m-\ell}
\|\mathcal N_{c_{j-1,k}}^\ell g_{j-1,k}\|_\infty\\
&\lesssim\lambda\left(
r_j^{2m}
+\sum_{\ell=1}^m
A_{\ell,j-1}r_j^{2(m-\ell)}r_{j-1}^{2\ell}
\right),
\end{aligned}
\]
where the last inequality follows from the definition
of $A_{\ell,j-1}$, \eqref{s:piece-budgets}, and
$r_{j-1}\le r_j$.
All implicit constants in these estimates are
independent of $K$.
Since at most $O(K)$ such functions contribute
to $F_{j,q}=P_{r_j,q}h_{j-1}$, we have
\[
\begin{aligned}
\|\mathcal N_{q_1}^mF_{j,q}\|_\infty
&\lesssim K\lambda\left(
r_j^{2m}
+\sum_{\ell=1}^m
A_{\ell,j-1}r_j^{2(m-\ell)}r_{j-1}^{2\ell}
\right)\\
&=\lambda r_j^{2m}
\left(K+\sum_{\ell=1}^m
K^{1-2\ell}A_{\ell,j-1}\right),
\qquad 1\le m\le4.
\end{aligned}
\]
For $j=1$, the same estimates follow from the
functions $f_\theta$ and $A_{m,0}$.

For any $a\in\mathbb R$ and Schwartz function
$F:\mathbb R^2\rightarrow\mathbb C$, we have
\[
\begin{aligned}
\|\mathcal N_a^m S_\lambda(F)\|_\infty
&\lesssim \|\mathcal N_a^m F\|_\infty\\
&\quad+
\sum_{p=2}^m\lambda^{1-p}
\sum_{\substack{\ell_1+\cdots+\ell_p=m\\
                 \ell_1,\ldots,\ell_p\ge1}}
\prod_{i=1}^p
\|\mathcal N_a^{\ell_i}F\|_\infty,
\qquad 1\le m\le4.
\end{aligned}
\]
Indeed, this follows by differentiating the identity
\[
S_\lambda(e(a^2s)F(x-2as,t+s))
=e(a^2s)S_\lambda(F(x-2as,t+s))
\]
$m$ times at $s=0$, applying the real chain rule,
and using
$\|S_\lambda^{(p)}\|_\infty
\lesssim\lambda^{1-p}$.

For $q_1\in I_{j,k}$, we have
$|q_1-c_{j,k}|\le r_j/2$. Using
\eqref{s:normal-identities} and the fact that for any
Schwartz function $u$,
\[
\|(D_x-q_1)^\ell P_{r_j,q}u\|_\infty
\lesssim r_j^\ell\|u\|_\infty,
\]
we obtain just like before
\[
\|\mathcal N_{c_{j,k}}^mP_{r_j,q}u\|_\infty
\lesssim
\sum_{\ell=0}^m r_j^{2(m-\ell)}
\|\mathcal N_{q_1}^\ell u\|_\infty,
\qquad 0\le m\le4.
\]
Since
\[
\int_{q_1\in I_{j,k}}
\mathbf1_{\{F_{j,q}\ne0\}}\,dq
\lesssim r_j^2,
\]
the definition of $g_{j,k}$ and the preceding
bounds give
\begin{equation}\label{s:incoming-derivatives}
\begin{aligned}
A_{1,j}
&\le C_1K^{-1}A_{1,j-1}+C_K,\\
A_{2,j}
&\le C_2K^{-3}A_{2,j-1}
+C_K(1+A_{1,j-1})^2,\\
A_{3,j}
&\le C_3K^{-5}A_{3,j-1}
+C_K(1+A_{1,j-1}+A_{2,j-1})^3,\\
A_{4,j}
&\le C_4K^{-7}A_{4,j-1}
+C_K(1+A_{1,j-1}+A_{2,j-1}+A_{3,j-1})^4,
\end{aligned}
\end{equation}
where $C_1,C_2,C_3,C_4$ are independent of $K$.

Choosing $K$ sufficiently large, the recurrences
and $A_{m,0}\lesssim1$ give
$\sup_jA_{m,j}<\infty$ successively for $m=1,2,3,4$.
The estimates for $f_{j,k}$ follow by the same
argument without truncation, and those for
$v_{j,k}$ by subtraction. Finally,
\eqref{s:normal-identities} and Bernstein's inequality
give the estimates for $N^mw_{j,k}$.
This proves \eqref{s:normal-amplitudes}.

To prove \eqref{s:removed-normal}, let $0\leq m\leq 2$.
Because $N$ is self adjoint, \eqref{s:normal-amplitudes} with $m$ replaced by $2m$, and \eqref{s:piece-budgets},
\[
\begin{aligned}
\sum_k\|N^m v_{j,k}\|_2^2
&=\sum_k\int_{\mathbb R^2}
N^{2m}v_{j,k}\,\overline{v_{j,k}}\,dx\,dt\\
&\le
\sup_k\|N^{2m}v_{j,k}\|_\infty
\sum_k\|v_{j,k}\|_1\\
&\lesssim
(\lambda r_j^{4m})(\lambda^{-1}V_j)
=r_j^{4m}V_j.
\end{aligned}
\]
Since $v_j=\sum_kv_{j,k}$ and the Fourier supports of
$v_{j,k}$ have bounded overlap, another application of
Plancherel gives
\[
\|N^m v_j\|_2^2
\lesssim\sum_k\|N^m v_{j,k}\|_2^2
\lesssim r_j^{4m}V_j.
\]
This completes the proof.
\end{proof}

\begin{theorem}\label{thm:s-normal-square}
For $m=1,2$, we have
\begin{equation}\label{s:normal-square-global}
\sum_{j=1}^J r_j^{-4m}\|N^mh_{j-1}\|_2^2
\lesssim E.
\end{equation}
\end{theorem}

\begin{proof}
By \eqref{s:pruning-inputs}, \eqref{E}, and Plancherel,
\[
\|N^mh_0\|_2\lesssim\delta^{2m}\sqrt E.
\]
Since $h_{j-1}=h_0-\sum_{b=1}^{j-1}v_b$,
\eqref{s:removed-normal} gives
\[
\begin{aligned}
r_j^{-2m}\|N^mh_{j-1}\|_2
&\lesssim r_j^{-2m}
\left(\delta^{2m}\sqrt E+
\sum_{b=1}^{j-1}r_b^{2m}\sqrt{V_b}\right)\\
&=K^{-2mj}\sqrt E+
\sum_{b=1}^{j-1}K^{-2m(j-b)}\sqrt{V_b}.
\end{aligned}
\]
By Cauchy--Schwarz and geometric summation,
\[
\begin{aligned}
\sum_{j=1}^J
\left(\sum_{b<j}K^{-2m(j-b)}\sqrt{V_b}\right)^2
&\le\sum_{j=1}^J
\left(\sum_{b<j}K^{-2m(j-b)}\right)
\left(\sum_{b<j}K^{-2m(j-b)}V_b\right)\\
&\le\sum_{j=1}^J\sum_{b<j}K^{-2m(j-b)}V_b\\
&=\sum_{b=1}^{J-1}V_b
\sum_{j=b+1}^JK^{-2m(j-b)}\\
&\le\sum_{b=1}^JV_b
\le E,
\end{aligned}
\]
where we used $\sum_{\ell=1}^\infty K^{-2m\ell}\le1$
and \eqref{s:energy-budget}. Combining the estimations finishes the proof.
\end{proof}

\section{The weak $L^6$ estimate}
\label{s:endpoint}

In this section, we prove Theorem~\ref{thm:mixed}.
The proof relies on Theorem~\ref{thm:s-maximal}, which we shall assume for the moment. We will defer its proof to Section~\ref{s:variance}.

\subsection{Bilinear estimates}

First let's recall our setup. Fix $L\ge1$, $A_0>0$, $R\ge1$, and $d_0>0$. Let
$\Theta_1,\Theta_2$ be disjoint finite index sets. For $i=1,2$, suppose
that the centers $(c_\theta)_{\theta\in\Theta_i}$ are $\delta$ separated
and lie in an interval $I_i\subset[-R,R]$, where
$\operatorname{dist}(I_1,I_2)\ge d_0$. Assume $0<\delta\le1$ and
\[
 \operatorname{supp}\widehat f_\theta\subset
 \{(\xi,\eta):|\xi-c_\theta|\le L\delta,
                  \ |\eta-\xi^2|\le A_0\delta^2\},
 \qquad f_\theta\in\mathcal S(\mathbb R^2).
\]
Write
\[
 F_i=\sum_{\theta\in\Theta_i}f_\theta,
 \qquad
 U^2=\sum_{\theta\in\Theta_1\cup\Theta_2}\|f_\theta\|_\infty^2,
 \qquad
 E=\sum_{\theta\in\Theta_1\cup\Theta_2}\|f_\theta\|_2^2.
\]
For $\alpha>0$ and $H\ge1$, define
\[
 \mathcal A_{\alpha,H}
 =\{X\in\mathbb R^2: |F_1(X)F_2(X)|\ge\alpha^2,\quad |F_1(X)|,|F_2(X)|\le H\alpha\}.
\]

\begin{proposition}\label{prop:s-balanced}
Under these assumptions,
\begin{equation}\label{se:balanced}
 \alpha^6|\mathcal A_{\alpha,H}|\le C H^2U^4E,
\end{equation}
where $C$ depends only on $L,A_0,R,d_0$ and other fixed choices. 
\end{proposition}
Later, we will apply this proposition only with
$R=4$ and $d_0=1$, after parabolic rescaling.
\begin{proof}
We may assume $U,E>0$. Set
\begin{equation}\label{se:threshold}
 \lambda=C_*\frac{HU^2}{\alpha},
\end{equation}
where $C_*$ is a sufficiently large constant depending only on the
fixed parameters. 

\emph{Pruning of $h_{i,0}$} For $i=1,2$, define
\[
 h_{i,0}
 =\sum_{\substack{\theta\in\Theta_i\\
                   \|f_\theta\|_\infty\le\lambda}}f_\theta.
\]
For each $i=1,2$, we apply the multistage pruning procedure in Section \ref{multiprune} to $h_{i,0}$. This gives two sequences $h_{i,j}
 =T_{r_j}^*S_{\lambda/r_j}(T_{r_j}h_{i,j-1})$. Fix the sufficiently large integer $K$ from
Theorem~\ref{thm:s-normal}, and set $r_j=K^j\delta$. Choose $0<r_*\le1$ sufficiently small that
\[
2(L+4)r_*\le d_0/2.
\]
We may assume $\delta<r_*/K$, and let $J$ be the largest integer
such that $r_J\le r_*$. Then, whenever $j\leq J$, we have
\[
|\xi_1-\xi_2|\ge d_0/2
\]
for all
$(\xi_i,\eta_i)\in\operatorname{supp}\widehat h_{i,j}$,
$i=1,2$. Let $M_{i,j}$ be the functions in \eqref{s:remembered-density}
associated with this sequence, and put $M_j=M_{1,j}+M_{2,j}$. By Equation \eqref{s:initial-density} and
Theorem~\ref{thm:s-maximal}, applied separately
to the two pruning sequences, we obtain
\begin{equation}\label{se:maximal-input}
 M_0\lesssim U^2,
 \qquad
 \left\|\sup_{0\le j\le J}|M_j-M_0|\right\|_2^2
 \lesssim\lambda^2E.
\end{equation}

We also use the following consequence of Equation \ref{spatial}
\begin{equation}\label{se:density-comparison}
 M_j(X)\lesssim(1+r_j|X-Y|)^8M_j(Y).
\end{equation}

\emph{Selecting the squares.}
At scale $j$, use the half-open squares
\[
 r_j^{-1}(m+[0,1)^2),\qquad m\in\mathbb Z^2.
\]
Each square at scale $r_{j}, j\geq 1$ is contained in a unique square at scale $r_{j-1}$. Fix a sufficiently large constant $C_0$ such that
$M_0\le C_0U^2/2$ everywhere. Select a square $Q$ at scale $r_j>r_0$ if
\[
 \inf_{X\in Q} M_j(X)>C_0U^2
\]
and for every $0\le i<j$, the unique square $Q_i$
at scale $r_i$ containing $Q$ satisfies
\[
 \inf_{X\in Q_i} M_i(X)\le C_0U^2.
\] Let $\Omega_j$ be the union of the selected squares at scale
$j$, and write $\Omega=\bigcup_{j=1}^J\Omega_j$.

If $Q$ is selected at scale $j$, its parent fails the condition at
scale $j-1$. Applying \eqref{se:density-comparison} on that parent
gives $M_{j-1}\lesssim U^2$ throughout $Q$. By the definition of $h_{i,0}$ and
Proposition~\ref{prop:s-pruning}, we have, for $X\in Q$,
\begin{equation}\label{se:stopped-error}
\begin{aligned}
 |F_i(X)-h_{i,j-1}(X)|
 &\le
 \sum_{\substack{\theta\in\Theta_i\\
                  \|f_\theta\|_\infty>\lambda}}
       \|f_\theta\|_\infty
       +|h_{i,0}(X)-h_{i,j-1}(X)|\\
 &\lesssim\lambda^{-1}\bigl(U^2+M_{i,j-1}(X)\bigr)
 \lesssim\frac{U^2}{\lambda}.
\end{aligned}
\end{equation}
By \eqref{se:threshold}, this is at most $\alpha/(100H)$ when
$C_*$ is sufficiently large. Consequently,
\[
 |h_{1,j-1}h_{2,j-1}|\ge\alpha^2/2
 \qquad\text{on }\mathcal A_{\alpha,H}\cap\Omega_j,
\]
using $|F_1F_2|\ge\alpha^2$ and $|F_i|\le H\alpha$ there.

On $\Omega_j$ we have $M_j\le2(M_j-M_0)$, so disjointness and
\eqref{se:maximal-input} also give
\begin{equation}\label{se:stopped-density}
 \sum_{j=1}^J\int_{\Omega_j}M_j^2
 \le4\int\sup_{0\le j\le J}|M_j-M_0|^2
 \lesssim\lambda^2E.
\end{equation}

\emph{Estimation on selected squares}
Fix a selected square $Q\subseteq\Omega_j$. As in
\eqref{s:positive-partition}, we decompose
\[
 h_{i,j-1}=\sum_k f_{i,j,k},\qquad i=1,2,
\]
where
\[
 \widehat f_{i,j,k}(\xi,\eta)
 =Q_{r_j,k}(\xi)\widehat h_{i,j-1}(\xi,\eta).
\]
Here the additional index $i$ distinguishes the two
pruning sequences. By \eqref{s:stage-pieces}, we also have
\[
 f_{i,j,k}
 =r_j^{-2}\int_{q_1\in I_{j,k}}
 P_{r_j,q}(P_{r_j,q}h_{i,j-1})\,dq.
\]
Recall that $P_{r_j,q}h_{i,j-1}\ne0$ only if
$|q_2-q_1^2|\lesssim r_j$. Thus Cauchy--Schwarz gives
\[
 |f_{i,j,k}(X)|^2
 \lesssim r_j^{-2}\int_{q_1\in I_{j,k}}
 |P_{r_j,q}(P_{r_j,q}h_{i,j-1})(X)|^2\,dq.
\]
On the other hand, by the rapid decay of $\check\rho$,
\[
 r_j^2|\check\rho(r_j(X-Y))|
 \lesssim W_{r_j}(X-Y).
\]
Hence, by Cauchy--Schwarz and $\int W_{r_j}=1$,
\[
 |P_{r_j,q}f(X)|^2
 \lesssim\int |f(Y)|^2W_{r_j}(X-Y)\,dY.
\]
Applying this to $f=P_{r_j,q}h_{i,j-1}$ and
summing over $k$, we obtain
\[
\begin{aligned}
 \sum_k|f_{i,j,k}(X)|^2
 &\lesssim r_j^{-2}\iint
 |P_{r_j,q}h_{i,j-1}(Y)|^2
 W_{r_j}(X-Y)\,dq\,dY\\
 &=H_{r_j}(h_{i,j-1})(X).
\end{aligned}
\]
Furthermore, by \eqref{s:decrements} and
\eqref{s:remembered-density},
\[
 M_{i,j}
 =H_{r_j}(h_{i,j-1})+\sum_{b=1}^{j-1}C_{i,b}
 \ge H_{r_j}(h_{i,j-1}),
\]
since $C_{i,b}\ge0$. Therefore,
\[
 \sum_k|f_{i,j,k}|^2
 \lesssim H_{r_j}(h_{i,j-1})\le M_{i,j}.
\]
Once again recall $f_{i,j,k}$ has Fourier support in a ball
of radius $O(r_j)$ centered at $(c_{j,k},c_{j,k}^2)$. Fix a Schwartz function $\varphi$ with Fourier support
in $B(0,1)$ and $|\varphi|\ge1$ on $[-1/2,1/2]^2$.
Let $X_Q$ be the center of $Q$ and define
\[
 \varphi_Q(X)=\varphi(r_j(X-X_Q)).
\]
Then $|\varphi_Q|\ge1$ on $Q$, and
$\operatorname{supp}\widehat{\varphi_Q}
\subset B(0,r_j)$.

As $(k,l)$ varies, the Fourier supports of
$\varphi_Q f_{1,j,k}f_{2,j,l}$ have $O(1)$ overlap. Indeed, the Fourier support of $\varphi_Q f_{1,j,k}f_{2,j,l}$
is contained in a ball of radius $O(r_j)$ centered at
\[
 (c_{j,k}+c_{j,l},c_{j,k}^2+c_{j,l}^2).
\]
Suppose two such balls, with centers $(a+b,a^2+b^2)$
and $(a'+b',a'^2+b'^2)$, intersect. Then
\[
 |(a+b)-(a'+b')|+
 |(a^2+b^2)-(a'^2+b'^2)|\lesssim r_j.
\]
Using $(b-a)^2=2(a^2+b^2)-(a+b)^2$ and the fact that  $
\operatorname{dist}(I_1,I_2)\ge d_0.
$ We obtain
\[
 |(b-a)-(b'-a')|\lesssim r_j.
\]
Consequently, $|a-a'|,|b-b'|\lesssim r_j$. Plancherel and Cauchy--Schwarz now give
\[
\begin{aligned}
 \int_Q|h_{1,j-1}h_{2,j-1}|^2
 &\le\|\varphi_Qh_{1,j-1}h_{2,j-1}\|_2^2\\
 &\lesssim\sum_{k,l}\|\varphi_Q f_{1,j,k}f_{2,j,l}\|_2^2\\
 &=\int|\varphi_Q|^2
 \left(\sum_k|f_{1,j,k}|^2\right)
 \left(\sum_l|f_{2,j,l}|^2\right)\\
 &\lesssim\int|\varphi_Q|^2M_{1,j}M_{2,j}\\
 &\le\int|\varphi_Q|^2M_j^2.
\end{aligned}
\]
For every $Y\in Q$, Equation \ref{se:density-comparison} and the rapid decay of $\varphi_Q$
give
\[
 \int|\varphi_Q(X)|^2M_j(X)^2\,dX
 \lesssim r_j^{-2}M_j(Y)^2.
\]
Averaging over $Y\in Q$ therefore yields
\[
 \int_Q|h_{1,j-1}h_{2,j-1}|^2\lesssim\int_QM_j^2.
\]
Summing over the selected squares and using
\eqref{se:stopped-density}, we obtain
\begin{equation}\label{se:stopped-product}
 \sum_{j=1}^J\int_{\Omega_j}|h_{1,j-1}h_{2,j-1}|^2
 \lesssim\lambda^2E.
\end{equation}
Since the product is at least $\alpha^2/2$ on
$\mathcal A_{\alpha,H}\cap\Omega_j$, it follows that
\[
 |\mathcal A_{\alpha,H}\cap\Omega|
 \lesssim\alpha^{-4}\lambda^2E
 \lesssim H^2\alpha^{-6}U^4E.
\]
\emph{The complement of the selected squares.}
Fix $X\notin\Omega$. By the selection condition and
\eqref{se:density-comparison}, we have
\[
 M_j(X)\lesssim U^2,\qquad 0\le j\le J.
\]
Since $r_J>r_*/K$ and $|\xi|\lesssim 1$ on
$\supp\widehat h_{i,J-1}$, there are only $O(1)$
indices $k$ for which $f_{i,J,k}\ne0$. Thus Cauchy--Schwarz and the
pointwise estimate established above give
\[
\begin{aligned}
 |h_{i,J-1}(X)|^2
 &\lesssim\sum_k|f_{i,J,k}(X)|^2\\
 &\lesssim M_{i,J}(X)
 \le M_J(X)\lesssim U^2.
\end{aligned}
\]
Since $M_{J-1}(X)\lesssim U^2$, the same argument
as in \eqref{se:stopped-error} gives
\[
 |F_i(X)-h_{i,J-1}(X)|
 \le\frac{\alpha}{100H}.
\]
Consequently there exists a constant $C>0$
\begin{equation}\label{se:no-crossing}
 |F_i(X)|\le CU+\frac{\alpha}{100H}.
\end{equation}
If $\alpha>2CU$, then $|F_i(X)|<\alpha$ for
$i=1,2$, so $\mathcal A_{\alpha,H}\setminus\Omega$
is empty.

If $\alpha\le2CU$, the inclusion
\[
 \mathcal A_{\alpha,H}
 \subseteq\{|F_1|\ge\alpha\}\cup\{|F_2|\ge\alpha\}
\]
and Plancherel give
\[
\begin{aligned}
 |\mathcal A_{\alpha,H}|
 &\le\alpha^{-2}(\|F_1\|_2^2+\|F_2\|_2^2)\\
 &\lesssim\alpha^{-2}E
 \lesssim\alpha^{-6}U^4E.
\end{aligned}
\]

This finishes the proof. 
\end{proof}

\subsection{Weak $L^3$ bilinear estimates}

For the remainder of this section, fix $L$ and $A_0$
and consider families in $\mathcal C_{L,A_0}(\delta)$
as defined in Section \ref{s:main-results}. Let $U,E$ be in Equation \ref{p:budgets}. Fix
$0<\delta\le 1/2$, and let $\mathcal K_\delta$ be the least constant such that
\begin{equation}\label{se:finite-constant}
 \|F\|_{6,\infty}
 \le\mathcal K_\delta U^{2/3}E^{1/6}
\end{equation}
for every family in $\mathcal C_{L,A_0}(\delta)$. There are
$O(\delta^{-1})$ number of $f_\theta$, so
\[
 \|F\|_\infty\le C\delta^{-1/2}U,
 \qquad \|F\|_2\le C\sqrt E,
\]
and consequently $\mathcal K_\delta\le C\delta^{-1/3}$. Our eventual goal is to prove that $\mathcal K_\delta\lesssim 1$. 

Without loss of generality assume $U,E>0$. Define
\begin{equation}\label{se:mass}
 m_\theta=\frac12\left(
 \frac{\|f_\theta\|_\infty^2}{U^2}
 +\frac{\|f_\theta\|_2^2}{E}\right),
 \qquad \sum_\theta m_\theta=1.
\end{equation}
For a set of indices $S\subset\Theta$, write
\[
 \begin{aligned}
 m_S=\sum_{\theta\in S}m_\theta,\qquad
 &F_S=\sum_{\theta\in S}f_\theta,\\
 U_S^2=\sum_{\theta\in S}\|f_\theta\|_\infty^2,\qquad
 &E_S=\sum_{\theta\in S}\|f_\theta\|_2^2.
 \end{aligned}
\]
The definition of the weight $m_S$ of $S$ gives
\begin{equation}\label{se:mass-budgets}
 U_S^2\le2U^2m_S,
 \qquad E_S\le2Em_S.
\end{equation}

\begin{lemma}\label{se:pair-lemma}
Suppose that $I,J\subset\mathbb R$ are intervals
of length $s\le1$ with
$s\le\operatorname{dist}(I,J)\le2s$.
Assume $s\ge4L\delta$. Define
\[
 F_I=\sum_{\theta:c_\theta\in I}f_\theta,\qquad
 F_J=\sum_{\theta:c_\theta\in J}f_\theta,
 \qquad
 m_I=\sum_{\theta:c_\theta\in I}m_\theta,\qquad
 m_J=\sum_{\theta:c_\theta\in J}m_\theta.
\]
For $H\ge1$, put
$B=(H^2+\mathcal K_\delta^6H^{-6})^{1/3}$.
Then
\begin{equation}\label{se:pair-estimate}
 \|F_I\overline{F_J}\|_{3,\infty}
 \lesssim B U^{4/3}E^{1/3}\sqrt{m_Im_J}.
\end{equation}
\end{lemma}

\begin{proof}
We may assume $m_I, m_J>0$. Also assume without loss of generality that $I$ lies to the
left of $J$, and let $a=\inf I$. Since $I,J$ have length
$s$ and $s\le\operatorname{dist}(I,J)\le2s$, we have
$I\cup J\subseteq[a,a+4s]$. Consider the change of variables
\[
 \xi=a+s\zeta,\qquad
 \eta=a^2+2as\zeta+s^2\tau.
\]
Under this change of variables, $I,J$ become intervals
of length one contained in $[0,4]$, with $\text{dist}(I,J)\in[1,2]$. 

For each $\theta$ with $c_\theta\in I\cup J$, define $g_\theta$ by
\[
 \widehat g_\theta(\zeta,\tau)
 =s^3\widehat f_\theta(a+s\zeta,a^2+2as\zeta+s^2\tau).
\]
Since $\xi=a+s\zeta$ and
$\eta-\xi^2=s^2(\tau-\zeta^2)$, we have
\[
 \supp\widehat g_\theta
 \subseteq
 \left\{(\zeta,\tau):
 \left|\zeta-\frac{c_\theta-a}{s}\right|
 \le L\frac{\delta}{s},\quad
 |\tau-\zeta^2|\le A_0\left(\frac{\delta}{s}\right)^2
 \right\}.
\]
The new centers $(c_\theta-a)/s$ are $\delta/s$-separated.
By Fourier inversion,
\[
 f_\theta(x,t)
 =e(ax+a^2t)g_\theta(s(x+2at),s^2t).
\]
The change of variables $(x,t)\mapsto(s(x+2at),s^2t)$
has Jacobian determinant $s^3$. Consequently,
\[
 \|f_\theta\|_\infty=\|g_\theta\|_\infty,
 \qquad
 \|f_\theta\|_2^2=s^{-3}\|g_\theta\|_2^2.
\]

Applying Proposition~\ref{prop:s-balanced} with $R=4$,
$d_0=1$ and scale $\delta/s$ to the families
$(m_I^{-1/2}g_\theta)_{\theta:c_\theta\in I}$ and
$(m_J^{-1/2}g_\theta)_{\theta:c_\theta\in J}$, and using
\eqref{se:mass-budgets}, we obtain, after changing
back to the original coordinates,
\[
 \left|\left\{X:
 \begin{aligned}
 |F_IF_J|&\ge\alpha^2\sqrt{m_Im_J},\\
 |F_I|&\le H\alpha\sqrt{m_I},\\
 |F_J|&\le H\alpha\sqrt{m_J}
 \end{aligned}
 \right\}\right|
 \lesssim H^2U^4E\alpha^{-6}.
\]

On the other hand, by \eqref{se:finite-constant}
and \eqref{se:mass-budgets},
\[
 |\{|F_I|>H\alpha\sqrt{m_I}\}|
 \lesssim\mathcal K_\delta^6H^{-6}U^4E\alpha^{-6},
\]
and similarly for $F_J$. Combining these estimates gives
\[
 |\{|F_IF_J|\ge\alpha^2\sqrt{m_Im_J}\}|
 \lesssim
 (H^2+\mathcal K_\delta^6H^{-6})U^4E\alpha^{-6}.
\]
By the definition of the weak $L^3$ norm, we obtain
\[
 \|F_I\overline{F_J}\|_{3,\infty}
 \lesssim BU^{4/3}E^{1/3}\sqrt{m_Im_J},
\]
as desired.
\end{proof}

\subsection{Interpolation estimates}

For $q>1$, let $q'=q/(q-1)$. We define a norm
$N_q$ equivalent to the weak $L^q$ quasi-norm by
\begin{equation}\label{eq:s-weak-norm}
 N_q(g)=\sup_{0<|\Omega|<\infty}
 |\Omega|^{-1/q'}\int_\Omega|g|,
\end{equation}
where $\Omega\subset\mathbb R^2$ is any Lebesgue measurable set. Then
\[
 \|g\|_{q,\infty}\le N_q(g)\le q'\|g\|_{q,\infty}.
\]

The following lemma is a slightly more general
form of \cite[Lemma~2.6]{DFGGL}.

\begin{lemma}\label{se:one-scale}
Let $(P_\nu)_\nu$ be a finite family of bounded linear
operators on $L^2+L^\infty$ satisfying
\[
 \max_\nu\|P_\nu\|_{\infty\to\infty}\lesssim 1,
 \qquad
 \left\|\sum_\nu P_\nu g_\nu\right\|_2^2
 \lesssim \sum_\nu\|g_\nu\|_2^2
\]
for every family $(g_\nu)_\nu$ in $L^2$.
If $f_\nu\in L^{3,\infty}(\mathbb R^2)$ satisfies
$P_\nu f_\nu=f_\nu$ for every $\nu$, then
\begin{equation}\label{se:one-scale-bound}
 \left\|\sum_\nu f_\nu\right\|_{3,\infty}
 \lesssim
 \left(\sum_\nu\|f_\nu\|_{3,\infty}^{3/2}\right)^{2/3}.
\end{equation}
\end{lemma}

\begin{proof}
Let $a_\nu=\|f_\nu\|_{3,\infty}$ and
$S=\sum_\nu a_\nu^{3/2}$. We may omit the terms
with $a_\nu=0$. By the definition of the weak
$L^3$ norm, we have
\[
 |\{|f_\nu|>t\}|\le a_\nu^3t^{-3}.
\]
Consequently,
\[
\begin{aligned}
 \|f_\nu\mathbf1_{\{|f_\nu|>t\}}\|_2^2
 &=t^2|\{|f_\nu|>t\}|
   +2\int_t^\infty u|\{|f_\nu|>u\}|\,du\\
 &\le 3a_\nu^3t^{-1}.
\end{aligned}
\]

Fix $\beta>0$ and set
\[
 t_\nu=\frac{c\beta a_\nu^{3/2}}{S},
\]
where $c>0$ is a sufficiently small constant.
Since $P_\nu f_\nu=f_\nu$, we have
\[
 \sum_\nu f_\nu
 =\sum_\nu P_\nu(f_\nu\mathbf1_{\{|f_\nu|\le t_\nu\}})
 +\sum_\nu P_\nu(f_\nu\mathbf1_{\{|f_\nu|>t_\nu\}}).
\]
By the $L^\infty$ boundedness of $P_\nu$,
\[
 \left\|\sum_\nu
 P_\nu(f_\nu\mathbf1_{\{|f_\nu|\le t_\nu\}})
 \right\|_\infty
 \lesssim\sum_\nu t_\nu=c\beta.
\]
Therefore by choosing $c$ sufficiently small, the left-hand side
is at most $\beta/2$. By Chebyshev's
inequality and the assumed $L^2$ estimate,
\[
\begin{aligned}
 \left|\left\{\left|\sum_\nu f_\nu\right|>\beta\right\}\right|
 &\le 4\beta^{-2}
 \left\|\sum_\nu
 P_\nu(f_\nu\mathbf1_{\{|f_\nu|>t_\nu\}})
 \right\|_2^2\\
 &\lesssim\beta^{-2}\sum_\nu
 \|f_\nu\mathbf1_{\{|f_\nu|>t_\nu\}}\|_2^2\\
 &\lesssim\beta^{-2}\sum_\nu a_\nu^3t_\nu^{-1}\\
 &\lesssim\beta^{-3}S^2.
\end{aligned}
\]
Taking the supremum over $\beta>0$, we obtain
\[
 \left\|\sum_\nu f_\nu\right\|_{3,\infty}^3
 \lesssim S^2
 =\left(\sum_\nu\|f_\nu\|_{3,\infty}^{3/2}\right)^2,
\]
which proves \eqref{se:one-scale-bound}.
\end{proof}

\Needspace{9\baselineskip}
\begin{lemma}\label{se:many-scales}
Let $(D_j)_{j\in\mathbb Z}$ be a sequence of Schwartz functions on $\mathbb R^2$ with
only finitely many nonzero terms. Suppose that $\widehat D_j$ is
supported in $c2^{-j}\le|u|\le C2^{-j}$, with fixed $0<c<C$.
There is no restriction on the other Fourier coordinate. Then
\begin{equation}\label{se:many-scales-bound}
 \left\|\sum_jD_j\right\|_{3,\infty}^2
 \lesssim\sum_j\|D_j\|_{3,\infty}^2.
\end{equation}
\end{lemma}

\begin{proof}
Choose a real valued smooth function $\chi$ on $\mathbb R$, equal to one on
$\{c\le|u|\le C\}$ and zero outside
$\{c/2<|u|<2C\}$. Define $P_j$ by
\[
 \widehat{P_jg}(u,v)=\chi(2^ju)\widehat g(u,v).
\]
For a finite sequence of functions $g=(g_j)$, set
$\mathcal R(g)=\sum_jP_jg_j$. At each $u$, only a bounded number of
the factors $\chi(2^ju)$ are nonzero. Plancherel therefore gives
\[
 \|\mathcal R(g)\|_2
 \lesssim \left\|(\sum_j|g_j|^2)^{1/2}\right\|_2.
\]
Since $P_j$ acts only in the $x$-variable, applying the Littlewood--Paley inequality
\cite[Theorem~6.1.2, inequality~(6.1.4)]{Grafakos} for $\mathbb R$ shows that for arbitrary Schwartz function $h:\mathbb{R}\rightarrow\mathbb C$, 
\[
 \left\|\left(\sum_j|P_j^*h|^2\right)^{1/2}
 \right\|_{4/3}\lesssim\|h\|_{4/3}.
\]
By Cauchy--Schwarz and H\"older's inequality (we use $L^4$ norm here but it is not special any $p>3$ will do),
\[
\begin{aligned}
 |\langle\mathcal R(g),h\rangle|
 &\le \int_{\mathbb R^2}
 \left(\sum_j|g_j|^2\right)^{1/2}
 \left(\sum_j|P_j^*h|^2\right)^{1/2}\\
 &\lesssim
 \left\|\left(\sum_j|g_j|^2\right)^{1/2}\right\|_4
 \|h\|_{4/3}.
\end{aligned}
\]
Hence, by duality,
\[
 \|\mathcal R(g)\|_4
 \lesssim
 \left\|\left(\sum_j|g_j|^2\right)^{1/2}\right\|_4.
\]
A truncation argument similar to that in the proof of Lemma \ref{se:one-scale} completes the proof.
\end{proof}

\subsection{Dyadic Decomposition}

Let $\mathcal W$ be the collection of ordered pairs
$(I,J)$ of left closed right open dyadic subintervals of $[0,2)$
of equal length, whose parents are adjacent, and such that
\begin{equation}\label{se:Whitney-pairs}
 |I|\le\operatorname{dist}(I,J)\le2|I|.
\end{equation}

For any interval $A\subset\mathbb R$, write
\[
 F_A=\sum_{\theta:c_\theta\in A}f_\theta,
 \qquad
 m_A=\sum_{\theta:c_\theta\in A}m_\theta.
\]
Then
\[
 |F|^2
 =\sum_\theta|f_\theta|^2
 +\sum_{(I,J)\in\mathcal W}F_I\overline{F_J}.
\]

Define
\[
 D_{\mathrm{near}}
 =\sum_\theta|f_\theta|^2
 +\sum_{\substack{(I,J)\in\mathcal W\\
                  |I|<4L\delta}}
 F_I\overline{F_J}.
\]
For every product $f_\theta\overline{f_{\theta'}}$
appearing in $D_{\mathrm{near}}$, we have
\[
 |c_\theta-c_{\theta'}|\le16L\delta.
\]
Since the centers are $\delta$-separated, each
$\theta$ is paired with only $O(1)$ indices $\theta'$.
Using
$2|f_\theta f_{\theta'}|
 \le|f_\theta|^2+|f_{\theta'}|^2$,
we obtain
\[
 |D_{\mathrm{near}}|
 \lesssim\sum_\theta|f_\theta|^2.
\]

Consequently,
\begin{equation}\label{se:near-pairs}
 \|D_{\mathrm{near}}\|_\infty\lesssim U^2,
 \qquad
 \|D_{\mathrm{near}}\|_1\lesssim E,
 \qquad
 \|D_{\mathrm{near}}\|_{3,\infty}
 \lesssim U^{4/3}E^{1/3}.
\end{equation}

It remains to estimate
\[
 |F|^2-D_{\mathrm{near}}
 =\sum_{\substack{(I,J)\in\mathcal W\\
                  |I|\ge4L\delta}}
 F_I\overline{F_J}.
\]

For $j\in\mathbb Z$, let
\[
 \mathcal W_j
 =\{(I,J)\in\mathcal W:
     |I|=|J|=2^{-j}\ge4L\delta\}.
\]

\subsection{Summing over the dyadic intervals}

\begin{proof}[Proof of Theorem~\ref{thm:mixed}]
Fix $0<\delta\le 1/2$ and a family in
$\mathcal C_{L,A_0}(\delta)$ with $U,E>0$.
Let $H\ge1$ and put
\[
 B=(H^2+\mathcal K_\delta^6H^{-6})^{1/3},
 \qquad
 D_j=\sum_{(I,J)\in\mathcal W_j}F_I\overline{F_J}.
\]
Then
\[
 |F|^2=D_{\mathrm{near}}+\sum_jD_j.
\]

We first verify that Lemmas~\ref{se:one-scale}
and \ref{se:many-scales} apply to these products.
Fix $j$ with $\mathcal W_j\ne\varnothing$,
put $s=2^{-j}$, and let $a_I$ be the center of $I$.
For every $(I,J)\in\mathcal W_j$,
\begin{equation}\label{se:product-plate}
 \supp\widehat{F_I\overline{F_J}}
 \subseteq
 \{(u,v):cs\le|u|\le Cs,\quad
             |v-2a_Iu|\le Cs^2\}.
\end{equation}

Indeed, since
\[
 \supp\widehat{F_I\overline{F_J}}
 \subseteq \supp\widehat F_I-\supp\widehat F_J,
\]
it suffices to consider
$(u,v)=(\xi-\xi',\eta-\eta')$, where
$(\xi,\eta)\in\supp\widehat f_\theta$ and
$(\xi',\eta')\in\supp\widehat f_{\theta'}$
for $c_\theta\in I$ and $c_{\theta'}\in J$.

Since $|I|=|J|=s$ and
$s\le\operatorname{dist}(I,J)\le2s$, we have
$s\le|c_\theta-c_{\theta'}|\le4s$.
By \eqref{s:cap-class} and $s\ge4L\delta$,
\[
 s/2\le s-2L\delta\le|\xi-\xi'|
 \le4s+2L\delta\le9s/2.
\]
Moreover, since $a_I$ is the center of $I$,
we have $|\xi-a_I|,|\xi'-a_I|\lesssim s$.
Thus
\[
\begin{aligned}
 |v-2a_Iu|
 &=|\eta-\eta'-2a_I(\xi-\xi')|\\
 &\le|\eta-\xi^2|+|\eta'-(\xi')^2|\\
 &\quad+|(\xi+\xi'-2a_I)(\xi-\xi')|\\
 &\lesssim\delta^2+s^2
 \lesssim s^2.
\end{aligned}
\]
This proves \eqref{se:product-plate}.

Choose fixed smooth compactly supported functions
$\varphi,\psi$ such that $\varphi=1$ on
$\{c\le|u|\le C\}$, $\varphi$ vanishes near zero,
and $\psi=1$ on $[-C,C]$. Define
\[
 p_I(u,v)
 =\varphi(u/s)\psi((v-2a_Iu)/s^2),
 \qquad
 \widehat{P_Ig}=p_I\widehat g.
\]
Then $P_I(F_I\overline{F_J})=F_I\overline{F_J}$.
The convolution kernel of $P_I$ is
\[
\check p_I(x,t)
=s^3\check\varphi(s(x+2a_It))
\check\psi(s^2t).
\]
whose $L^1$ norm is bounded independently of $I$
and $s$.

If $p_I(u,v)\ne0$, then
\[
 \left|a_I-\frac{v}{2u}\right|\lesssim s.
\]
The centers $a_I$ are $s$-separated, so only $O(1)$
such multipliers are nonzero at any frequency.
Each $I$ also has at most four possible partners
$J$. Thus, with the operators indexed by $(I,J)$,
Plancherel gives the $L^2$ hypothesis of
Lemma~\ref{se:one-scale}.

Applying Lemmas~\ref{se:one-scale}
and \ref{se:pair-lemma}, we obtain
\[
 \|D_j\|_{3,\infty}
 \lesssim
 BU^{4/3}E^{1/3}
 \left(
 \sum_{(I,J)\in\mathcal W_j}(m_Im_J)^{3/4}
 \right)^{2/3}.
\]

By \eqref{se:product-plate}, $\widehat D_j$ is
supported in $c2^{-j}\le|u|\le C2^{-j}$.
Lemma~\ref{se:many-scales} therefore gives
\[
\begin{aligned}
 \left\|\sum_jD_j\right\|_{3,\infty}^2
 &\lesssim \sum_j\|D_j\|_{3,\infty}^2\\
 &\lesssim B^2U^{8/3}E^{2/3}
 \sum_j
 \left(
 \sum_{(I,J)\in\mathcal W_j}(m_Im_J)^{3/4}
 \right)^{4/3}.
\end{aligned}
\]
Thus it remains to prove that
\begin{equation}\label{se:all-levels-mass}
 \sum_j
 \left(
 \sum_{(I,J)\in\mathcal W_j}(m_Im_J)^{3/4}
 \right)^{4/3}
 \lesssim1.
\end{equation}

Let $\mu=\sum_\theta m_\theta\delta_{c_\theta}$ and define
\[
 M_r(x)=\mu([x-r,x+r]),\qquad
 \mathcal P(r)=\int M_r(x)^{2/3}\,d\mu(x).
\]
Clearly, $\mathcal P(r)$ is increasing and
$0\le\mathcal P(r)\le1$.

Fix $j$ and put $s=2^{-j}$. For each dyadic interval $I$
of length $s$, let $9I$ denote the concentric interval
of length $9s$. Since the intervals $9I$ have bounded
overlap and each $I$ has only $O(1)$ number of $J$ such that $(I,J)\in \mathcal W_j$,
\[
 \sum_{(I,J)\in\mathcal W_j}\mu(9I)\lesssim1.
\]
Thus H\"older's inequality gives
\[
 \left(
 \sum_{(I,J)\in\mathcal W_j}(m_Im_J)^{3/4}
 \right)^{4/3}
 \lesssim
 \sum_{(I,J)\in\mathcal W_j}
 \frac{m_Im_J}{\mu(9I)^{1/3}},
\]
where terms with zero mass are omitted.

For every $x\in I$ and $(I,J)\in\mathcal W_j$, we have
\[
 M_{4s}(x)\le\mu(9I),\qquad
 J\subseteq[x-4s,x+4s]\setminus[x-s,x+s].
\]
Since the partners $J$ of each $I$ are disjoint,
\[
\begin{aligned}
 \sum_{(I,J)\in\mathcal W_j}
 \frac{m_Im_J}{\mu(9I)^{1/3}}
 &\le
 \int\frac{M_{4s}(x)-M_s(x)}
 {M_{4s}(x)^{1/3}}\,d\mu(x)\\
 &\lesssim
 \int\bigl(M_{4s}(x)^{2/3}
           -M_s(x)^{2/3}\bigr)\,d\mu(x)\\
 &=\mathcal P(4s)-\mathcal P(s).
\end{aligned}
\]
Here we used the elementary inequality
\[
 \frac{a-b}{a^{1/3}}
 \le\frac32(a^{2/3}-b^{2/3}),
 \qquad 0\le b\le a,\quad a>0.
\]
Summing over $j$ and telescoping gives
\[
 \sum_j
 \left(
 \sum_{(I,J)\in\mathcal W_j}(m_Im_J)^{3/4}
 \right)^{4/3}
 \lesssim
 \sum_j\bigl(\mathcal P(2^{2-j})
             -\mathcal P(2^{-j})\bigr)
 \le2.
\]

Consequently,
\[
 \left\|\sum_jD_j\right\|_{3,\infty}^2
 \lesssim B^2U^{8/3}E^{2/3}.
\]

Since $|F|^2=D_{\mathrm{near}}+\sum_jD_j$,
combining the preceding estimate with
\eqref{se:near-pairs} and using
\eqref{eq:s-weak-norm}, we obtain
\[
 \|F\|_{6,\infty}^2
 =\||F|^2\|_{3,\infty}
 \lesssim (1+B)U^{4/3}E^{1/3}
 \lesssim BU^{4/3}E^{1/3},
\]
where the last inequality follows from $B\ge1$.
Taking the supremum over all families defining
$\mathcal K_\delta$ and cubing gives
\[
 \mathcal K_\delta^6
 \le C(H^2+\mathcal K_\delta^6H^{-6}),
\]
where $C>0$ is a constant. Choosing $H$ sufficiently large that $CH^{-6}\le1/2$,
we obtain
\[
 \mathcal K_\delta^6\le2CH^2.
\]
Since $H$ is independent of $\delta$, this proves
Theorem~\ref{thm:mixed}.
\end{proof}

\section{The main $L^2$ estimate}
\label{s:variance}

Consider the pruning sequence defined in Equation \ref{s:pruning-sequence}. In this section, we prove Theorem \ref{thm:s-maximal} used in the previous section. 

\subsection{Preliminaries}

For $s>0$, define
\begin{equation}\label{sv:Gaussian-identities}
 G_s(h)(x,t)=\sqrt2s\int_{\mathbb R}
 e^{-2\pi s^2(x-y)^2}|h(y,t)|^2\,dy.
\end{equation}
The Gaussian has integral one, and its Fourier transform gives
\[
 \widehat{G_s(h)}(\xi,\eta)
 =e^{-\pi\xi^2/(2s^2)}\widehat{|h|^2}(\xi,\eta).
\]
We first establish an estimate for the quantity 
\begin{equation}\label{sv:variance}
 \mathcal V=\sum_{j=1}^J
 \left(\|G_{r_j}(h_{j-1})\|_2^2-\|G_{r_{j-1}}(h_{j-1})\|_2^2\right).
\end{equation}
Here each summand in $\mathcal V$ is nonnegative. Indeed, put
\begin{equation}\label{sv:variance-weight}
 w(z)=e^{-\pi z^2}-e^{-\pi K^2z^2}\ge0.
\end{equation}
Since $r_{j-1}=r_j/K$, Plancherel gives
\[
 \mathcal V=\sum_{j=1}^J\int_{\mathbb R^2}
 w(\xi/r_j)|\widehat{|h_{j-1}|^2}(\xi,\eta)|^2\,d\xi\,d\eta.
\]

\begin{theorem}\label{thm:s-variance}
For the pruning sequence defined by \eqref{s:pruning-sequence}, and for the $E$ chosen in \eqref{E}, 
\[
 \mathcal V\lesssim \lambda^2E.
\]
The constant is independent of $\delta$ and $J$.
\end{theorem}

\emph{A multilinear form.}
Since $G_s(h)$ averages $|h|^2$, its squared $L^2$ norm involves
four copies of $h$. To compare such expressions, recall that
$\|h\|_4^4=\|\widehat h*\widehat h\|_2^2$. We can rewrite it as 
\[
\begin{aligned}
\|h\|_4^4
=\iiint
&\widehat h(\zeta_1)\widehat h(\zeta-\zeta_1)\\
&\times\overline{
\widehat h(\zeta_3)\widehat h(\zeta-\zeta_3)}
\,d\zeta_1\,d\zeta_3\,d\zeta.
\end{aligned}
\]

Given three points $\zeta_i=(\xi_i,\eta_i)$ on the frequency plane for $i=1,2,3$, we define $\zeta_4=\zeta_1+\zeta_2-\zeta_3$. Set
\[
 u=\xi_1-\xi_3,\qquad v=\xi_1-\xi_4.
\] 

For any bounded measurable function $m(u,v): \mathbb R^2\rightarrow\mathbb C$, if we define a multilinear form $\mathcal I[m](h_1,h_2,h_3,h_4)$ for Schwartz functions $h_i:\mathbb R^2\rightarrow\mathbb C, 1\leq i\leq 4$ given by
\[
 \mathcal I[m](h_1,h_2,h_3,h_4)
 =\int_{(\mathbb R^2)^3}m(u,v)
 \widehat h_1(\zeta_1)\widehat h_2(\zeta_2)
 \overline{\widehat h_3(\zeta_3)\widehat h_4(\zeta_4)}
 \,d\zeta_1\,d\zeta_2\,d\zeta_3,
\]
then
$\mathcal I[1](h,h,h,h)=\|h\|_4^4$. $\mathcal I[m]$ is a multilinear form that is linear in the first two variables and conjugate linear in the last two variables. Later we will need the following elementary estimates
\begin{equation}\label{ele}
|\mathcal I[m](h_1,h_2,h_3,h_4)|
\le\|\widehat m\|_1
\|h_1\|_1\prod_{i=2}^4\|h_i\|_\infty,
\end{equation}

and 
\begin{equation}\label{ele2}
|\mathcal I[m](h_1,h_2,h_3,h_4)|
\le\|\widehat m\|_1
\|h_1\|_2\|h_2\|_2
\|h_3\|_\infty\|h_4\|_\infty;
\end{equation}

both follow from
\[
\begin{aligned}
\mathcal I[m](h_1,h_2,h_3,h_4)
={}&\iint\widehat m(y,z)
\int h_1(x+y+z,t)h_2(x,t)\\
&\times\overline{h_3(x+y,t)h_4(x+z,t)}
\,dx\,dt\,dy\,dz.
\end{aligned}
\]

Similar for other indices. A direct calculation also shows
\begin{equation}\label{sv:G-quartic}
 \|G_s(h)\|_2^2
 =\mathcal I[e^{-\pi u^2/s^2}](h,h,h,h)
 =\mathcal I[e^{-\pi v^2/s^2}](h,h,h,h).
\end{equation}

Define
\[
\begin{aligned}
 Q_s(h)&=\mathcal I[e^{-\pi(u^2+v^2)/s^2}](h,h,h,h),\\
 \mathcal E_s(h)&=\mathcal I[\Phi(u/s)\Phi(v/s)](h,h,h,h),
 \qquad \Phi(z)=1-e^{-\pi z^2}.
\end{aligned}
\]

\begin{lemma}\label{sv:quartic-identity}
We have $Q_s(h)\ge0$ and
\begin{equation}\label{sv:defect}
 2\|G_s(h)\|_2^2=Q_s(h)+\|h\|_4^4-\mathcal E_s(h).
\end{equation}
\end{lemma}

\begin{proof}
A direct calculation shows
\[
 u^2+v^2
 =\frac12(\xi_1-\xi_2)^2
 +\frac12(\xi_3-\xi_4)^2.
\]
Setting $\zeta=\zeta_1+\zeta_2=(\xi,\eta)$, we obtain
\[
 Q_s(h)=\int_{\mathbb R^2}
 \left|
 \int_{\mathbb R^2}
 e^{-\pi(2\xi_1-\xi)^2/(2s^2)}
 \widehat h(\zeta_1)\widehat h(\zeta-\zeta_1)
 \,d\zeta_1
 \right|^2d\zeta\ge0.
\]
The identity \eqref{sv:defect} follows from
\eqref{sv:G-quartic} and
\[
 e^{-\pi u^2/s^2}+e^{-\pi v^2/s^2}
 =1+e^{-\pi(u^2+v^2)/s^2}-\Phi(u/s)\Phi(v/s).
\]
\end{proof}

Applying \eqref{sv:defect} to $h_{j-1}$ at scales
$r_j$ and $r_{j-1}$, we obtain after some rearranging:
\begin{equation}\label{sv:variance-telescope}
\begin{aligned}
 2\mathcal V
 ={}&Q_{r_J}(h_J)-Q_{\delta}(h_0)
 -\mathcal E_{r_J}(h_J)+\mathcal E_{\delta}(h_0)\\
 &+\sum_{b=1}^{J}\bigl[
 Q_{r_b}(h_{b-1})-Q_{r_b}(h_b)\\
 &\qquad\qquad
 -\mathcal E_{r_b}(h_{b-1})+\mathcal E_{r_b}(h_b)
 \bigr].
\end{aligned}
\end{equation}
We will estimate the terms on the right hand side separately. 

\subsection{Changes under pruning}

We first show that 
\begin{equation}\label{sv:Q-changes}
\begin{aligned}
\bigl|Q_{r_b}(h_{b-1})-Q_{r_b}(h_b)\bigr|
&\lesssim \lambda^2V_b,
&&1\le b\le J,\\
Q_{r_J}(h_{J})
&\lesssim \lambda^2E,
\end{aligned}
\end{equation}

where $V_b$ is previously defined in Equation \ref{s:pruning-loss}. To see why, we first expand
\begin{equation}\label{diff}
\begin{aligned}
&Q_{r_b}(h_{b-1})-Q_{r_b}(h_b)\\
&=\mathcal I[e^{-\pi(u^2+v^2)/r_b^2}]
(v_b,h_{b-1},h_{b-1},h_{b-1})\\
&\quad+\mathcal I[e^{-\pi(u^2+v^2)/r_b^2}]
(h_b,v_b,h_{b-1},h_{b-1})\\
&\quad+\mathcal I[e^{-\pi(u^2+v^2)/r_b^2}]
(h_b,h_b,v_b,h_{b-1})\\
&\quad+\mathcal I[e^{-\pi(u^2+v^2)/r_b^2}]
(h_b,h_b,h_b,v_b).
\end{aligned}
\end{equation} 
Using \eqref{s:stage-pieces}, we can further expand Equation \ref{diff} by substituting 
\[
h_{b-1}=\sum_k f_{b,k},\qquad
h_b=\sum_k g_{b,k},\qquad
v_{b,k}=f_{b,k}-g_{b,k}.
\]
Since $\xi_1+\xi_2=\xi_3+\xi_4$ and if we assume $(\xi_i,\eta_i)$ is in the Fourier support of some $\omega_{b,k_i}\in\{f_{b,k_i}, g_{b,k_i}, v_{b,k_i}\}$ for each $1\leq i\leq 4$, then 
\[
|\xi_i-(k_i+1/2)r_b|\le2r_b,
\]
and only indices satisfying $|k_1+k_2-k_3-k_4|\le8$
will contribute to the expansion of the right hand side of Equation \ref{diff}. We may therefore write the four indices as
\[
k,\quad k+d+e+\ell,\quad k+d,\quad k+e,
\qquad |\ell|\le8.
\]

From that we can deduce
\[
|u/r_b+d|\le4,\qquad |v/r_b+e|\le4.
\]

Choose \(\chi\in C_c^\infty(\mathbb R)\) equal to one on \([-4,4]\) and supported in \([-5,5]\). Define
\[
m_{d,e}(x,y)=
\chi(x)\chi(y)e^{-\pi((x-d)^2+(y-e)^2)}.
\]

For any large integer $M\in\mathbb Z^+$, using \eqref{ele} we can upper bound as follows: 
\begin{equation}
\begin{aligned}
    |\mathcal I[e^{-\pi(u^2+v^2)/r_b^2}](v_b,h_{b-1},h_{b-1},h_{b-1})| &\leq \sum_{k,d,e,|\ell|\leq 8} \|\widehat m_{d,e}\|_1
\|v_{b,k}\|_1
\|f_{b,k+d+e+\ell}\|_\infty
\|f_{b,k+d}\|_\infty
\|f_{b,k+e}\|_\infty\\
&\lesssim
\sum_{k,d,e,|\ell|\leq 8}\frac{\lambda^3\|v_{b,k}\|_1}
{(1+|d|+|e|)^M}\lesssim \lambda^2 V_b.
\end{aligned}
\end{equation}
where the second inequality follows from \eqref{s:normal-amplitudes} with $m=0$, and the last inequality follows from \eqref{s:piece-budgets}. Other terms on the right hand side of \eqref{diff} can be bounded similarly. This proves $\bigl|Q_{r_b}(h_{b-1})-Q_{r_b}(h_b)\bigr|\lesssim \lambda^2V_b$ for $1\le b\le J$. 

The proof for $Q_{r_J}(h_J)\lesssim \lambda^2 E$ is similar. We use \eqref{ele2} to obtain
\[
\begin{aligned}
Q_{r_J}(h_J)
&\leq \sum_{k,d,e,|\ell|\leq 8} \|\widehat m_{d,e}\|_1
\|g_{J,k}\|_2
\|g_{J,k+d+e+\ell}\|_2
\|g_{J,k+d}\|_\infty
\|g_{J,k+e}\|_\infty\\
&\lesssim
\sum_{k,d,e,|\ell|\leq 8}\frac{\lambda^2\|g_{J,k}\|_2 \|g_{J,k+d+e+\ell}\|_2}
{(1+|d|+|e|)^M}. 
\end{aligned}
\]

By Cauchy–Schwarz in \(k\),
\[
\begin{aligned}
&\sum_k\|g_{J,k}\|_2\|g_{J,k+d+e+\ell}\|_2\\
&\le
\left(\sum_k\|g_{J,k}\|_2^2\right)^{1/2}
\left(\sum_k\|g_{J,k+d+e+\ell}\|_2^2\right)^{1/2}\\
&=\sum_k\|g_{J,k}\|_2^2.
\end{aligned}
\]

Choosing \(M\) large and summing over \(d,e,\ell\) therefore gives
\[
Q_{r_J}(h_J)
\lesssim\lambda^2\sum_k\|g_{J,k}\|_2^2.
\]

Since \(g_{J,k}=f_{J,k}-v_{J,k}\),
\[
\begin{aligned}
\sum_k\|g_{J,k}\|_2^2
&\le 2\sum_k\|f_{J,k}\|_2^2
+2\sum_k\|v_{J,k}\|_2^2\\
&\lesssim E+V_J
\lesssim E,
\end{aligned}
\]

By \eqref{cos} and the fact that pruning decreases
the $L^2$ norm,
\[
\sum_k\|f_{J,k}\|_2^2
\le \|h_{J-1}\|_2^2
\le \|h_0\|_2^2
\le E.
\]
Moreover, by \eqref{s:removed-normal} with $m=0$, we have
$\sum_k\|v_{J,k}\|_2^2\lesssim V_J$. $V_J\leq E$ follows from \eqref{s:energy-budget}.\\

We now estimate $\mathcal E_{r_b}(h_{b-1})-\mathcal E_{r_b}(h_b)$.
Unlike the Gaussian multiplier $e^{-\pi(u^2+v^2)/r_b^2}$ in $Q_{r_b}$, the multiplier
$\Phi(u/r_b)\Phi(v/r_b)$ does not decay as $|u|,|v|\to\infty$.
To obtain a decaying multiplier, we exploit the algebraic structure
of the parabola. Set $\nu_i=\eta_i-\xi_i^2$ for $1\le i\le4$.
Since $\zeta_1+\zeta_2=\zeta_3+\zeta_4$, we have
\[
\nu_1+\nu_2-\nu_3-\nu_4
=-2(\xi_1-\xi_3)(\xi_1-\xi_4)=-2uv.
\]
Define the smooth function
\[
a(z)=\frac{\Phi(z)}{z^2},\qquad a(0)=\pi.
\]
We therefore obtain
\begin{equation}\label{sv:defect-multiplier}
\Phi(u/r_b)\Phi(v/r_b)
=\frac{(\nu_1+\nu_2-\nu_3-\nu_4)^2}{4r_b^4}
a(u/r_b)a(v/r_b).
\end{equation}
The advantage of this identity is that
\[
|a^{(q)}(z)|\lesssim_q(1+|z|)^{-2-q},
\qquad q\ge0,
\]
and, by the definition of $N=D_t-D_x^2$,
\[
\widehat{N^q h_i}(\zeta_i)
=(\eta_i-\xi_i^2)^q\widehat h_i(\zeta_i)
=\nu_i^q\widehat h_i(\zeta_i),
\qquad q=1,2.
\]
Thus expanding $(\nu_1+\nu_2-\nu_3-\nu_4)^2$
in \eqref{sv:defect-multiplier} allows us to apply
the derivative bounds established in Section~2.4.

We next establish an analogue of the preceding Gaussian multiplier
estimate for $a(u/r_b)a(v/r_b)$. Suppose $w_i=\sum_k w_{i,k}$ for $1\le i\le4$, where
\[
\supp\widehat w_{i,k}
\subseteq\{(\xi,\eta):|\xi-c_{b,k}|\le2r_b\}.
\]
As before, only index configurations
$(k,k+d+e+\ell,k+d,k+e)$ with $|\ell|\le8$ contribute.
Using the same cutoff $\chi$ as before, define
\[
n_{d,e}(x,y)=\chi(x)\chi(y)a(x-d)a(y-e).
\]
On the corresponding Fourier supports, we have
\[
a(u/r_b)a(v/r_b)=n_{d,e}(u/r_b+d,v/r_b+e).
\]
The derivative bounds for $a$ give
\[
\|\widehat n_{d,e}\|_1
\lesssim (1+|d|)^{-2}(1+|e|)^{-2}.
\]
Hence, by \eqref{ele2},
\[
\begin{aligned}
&|\mathcal I[a(u/r_b)a(v/r_b)](h_1,h_2,h_3,h_4)|\\
&\quad\lesssim
\sum_{k,d,e,|\ell|\le8}
\frac{
\|h_{1,k}\|_2
\|h_{2,k+d+e+\ell}\|_2
\|h_{3,k+d}\|_\infty
\|h_{4,k+e}\|_\infty
}{(1+|d|)^2(1+|e|)^2}.
\end{aligned}
\]
Applying Cauchy--Schwarz in $k$ and summing over $d,e,\ell$ gives
\begin{equation}\label{sv:elementary}
\begin{aligned}
&|\mathcal I[a(u/r_b)a(v/r_b)](h_1,h_2,h_3,h_4)|\\
&\quad\lesssim
\left(\sum_k\|h_{1,k}\|_2^2\right)^{1/2}
\left(\sum_k\|h_{2,k}\|_2^2\right)^{1/2}
\sup_k\|h_{3,k}\|_\infty
\sup_k\|h_{4,k}\|_\infty.
\end{aligned}
\end{equation}
The same estimate holds with other indices permutations.

Substituting $h_b=h_{b-1}-v_b$ and expanding
$(\nu_1+\nu_2-\nu_3-\nu_4)^2$ in
\eqref{sv:defect-multiplier}, we write
$\mathcal E_{r_b}(h_{b-1})-\mathcal E_{r_b}(h_b)$
as a finite linear combination of terms of the form
\[
r_b^{-4}\mathcal I[a(u/r_b)a(v/r_b)]
(N^{q_1}w_1,N^{q_2}w_2,N^{q_3}w_3,N^{q_4}w_4),
\]
where $w_i\in\{h_{b-1},v_b\}$, at least one $w_i$ equals
$v_b$, and $q_1,\ldots,q_4$ are nonnegative integers satisfying
$q_1+q_2+q_3+q_4=2$.

First consider the terms for which at least two of the $w_i$
equal $v_b$. For example, if $w_1=w_2=v_b$, then
\eqref{sv:elementary} gives
\[
\begin{aligned}
&r_b^{-4}\big|
\mathcal I[a(u/r_b)a(v/r_b)]
(N^{q_1}v_b,N^{q_2}v_b,N^{q_3}w_3,N^{q_4}w_4)
\big|\\
&\quad\lesssim r_b^{-4}
\left(\sum_k\|N^{q_1}v_{b,k}\|_2^2\right)^{1/2}
\left(\sum_k\|N^{q_2}v_{b,k}\|_2^2\right)^{1/2}\\
&\qquad\qquad\times
\sup_k\|N^{q_3}w_{3,k}\|_\infty
\sup_k\|N^{q_4}w_{4,k}\|_\infty\\
&\quad\lesssim r_b^{-4}
(r_b^{2q_1}\sqrt{V_b})
(r_b^{2q_2}\sqrt{V_b})
(\lambda r_b^{2q_3})
(\lambda r_b^{2q_4})\\
&\quad=\lambda^2V_b,
\end{aligned}
\]
where the second inequality follows from
\eqref{s:removed-normal} and \eqref{s:normal-amplitudes}.
The same bound holds for other choices of indices.
Summing over $b$ and using \eqref{s:energy-budget},
the total contribution of these terms is bounded by
$C\lambda^2E$.

Similarly, suppose exactly one of the $w_i$ equals $v_b$,
and $q_j\ge1$ for some $j$ with $w_j=h_{b-1}$.
Without loss of generality, assume $w_1=v_b$ and $q_2\ge1$.
By \eqref{sv:elementary}, the corresponding term is bounded by
\[
\begin{aligned}
&r_b^{-4}
\left(\sum_k\|N^{q_1}v_{b,k}\|_2^2\right)^{1/2}
\left(\sum_k\|N^{q_2}f_{b,k}\|_2^2\right)^{1/2}\\
&\qquad\times
\sup_k\|N^{q_3}f_{b,k}\|_\infty
\sup_k\|N^{q_4}f_{b,k}\|_\infty\\
&\lesssim
r_b^{-4}r_b^{2q_1}\sqrt{V_b}
\left(\sum_k\|N^{q_2}f_{b,k}\|_2^2\right)^{1/2}
\lambda^2r_b^{2q_3+2q_4}\\
&=\lambda^2\sqrt{V_b}\,r_b^{-2q_2}
\left(\sum_k\|N^{q_2}f_{b,k}\|_2^2\right)^{1/2},
\end{aligned}
\]
where the inequality follows from \eqref{s:removed-normal}
and \eqref{s:normal-amplitudes}, and the last equality uses
$q_1+q_2+q_3+q_4=2$.
Summing over $b$, Cauchy--Schwarz gives
\[
\begin{aligned}
&\lambda^2\sum_{b=1}^J
\sqrt{V_b}\,r_b^{-2q_2}\|N^{q_2}h_{b-1}\|_2\\
&\quad\le
\lambda^2
\left(\sum_{b=1}^J V_b\right)^{1/2}
\left(\sum_{b=1}^J
r_b^{-4q_2}\|N^{q_2}h_{b-1}\|_2^2\right)^{1/2}\\
&\quad\lesssim\lambda^2E,
\end{aligned}
\]
by \eqref{s:energy-budget} and \eqref{s:normal-square-global}.

The remaining four terms have $w_i=v_b$, $q_i=2$, and
$w_j=h_{b-1}$, $q_j=0$ for all $j\ne i$. Since $a$ is real and even, a direct calculation shows that the sum of these four terms is
\[
L_b=r_b^{-4}\operatorname{Re}
\mathcal I[a(u/r_b)a(v/r_b)]
(N^2v_b,h_{b-1},h_{b-1},h_{b-1}).
\]

Combining the preceding estimates gives
\begin{equation}\label{sv:linearization}
\sum_{b=1}^J
\left|
\mathcal E_{r_b}(h_{b-1})-\mathcal E_{r_b}(h_b)-L_b
\right|
\lesssim\lambda^2E.
\end{equation}

\subsection{Estimation of $L_b$}

By \eqref{sv:elementary}, \eqref{s:removed-normal},
and \eqref{s:normal-amplitudes}, we have
\[
|L_b|\lesssim\lambda^2\sqrt{V_b}\sqrt E.
\]
However, \eqref{s:energy-budget} does not give a uniform bound
for $\sum_b\sqrt{V_b}$. We will prove
\begin{equation}\label{sv:L-bound}
\sum_{b=1}^J|L_b|
\lesssim\lambda^2E+\lambda\sqrt E\sqrt{\mathcal V}.
\end{equation}

Choose an even function $\omega_1\in C_c^\infty(\mathbb R)$
with values in $[0,1]$, equal to one on $[-1,1]$
and supported in $[-2,2]$.
Set $\omega(u,v)=\omega_1(u)\omega_1(v)$ and define
\[
\begin{aligned}
\psi_0(u,v)&=\omega(u,v),\\
\psi_m(u,v)&=\omega(K^{-m}u,K^{-m}v)
-\omega(K^{1-m}u,K^{1-m}v),\qquad m\ge1.
\end{aligned}
\]
Then $\sum_{m=0}^\infty\psi_m=1$, so we may write
\[
L_b=\sum_{m=0}^\infty L_{b,m},
\]
where
\[
\begin{aligned}
L_{b,m}={}&r_b^{-4}\operatorname{Re}
\mathcal I[\psi_m(u/r_b,v/r_b)a(u/r_b)a(v/r_b)]\\
&\qquad(N^2v_b,h_{b-1},h_{b-1},h_{b-1}).
\end{aligned}
\]
For $m\ge1$, the multiplier in $L_{b,m}$ is supported in
\[
K^{m-1}r_b\le\max(|u|,|v|)\le2K^mr_b.
\]

\begin{lemma}\label{sv:cubic}
Define the Fourier projection $P_{r_j}$ by
\[
\widehat{P_{r_j}f}(\xi,\eta)
=\mathbf1_{\{r_j/K\le|\xi|\le2r_j\}}
\widehat f(\xi,\eta).
\]
Then, for $1\le b<j\le J$,
\begin{equation}\label{sv:cubic-estimate}
\begin{aligned}
&\Big|\mathcal I[
\psi_{j-b}(u/r_b,v/r_b)a(u/r_b)a(v/r_b)]
(N^2v_b,h_{j-1},h_{j-1},h_{j-1})\Big|\\
&\quad\lesssim\frac{r_b}{r_j}\|N^2v_b\|_2
\left(
\lambda\|P_{r_j}(|h_{j-1}|^2)\|_2
+\lambda^2r_j^{-2}\|Nh_{j-1}\|_2
\right).
\end{aligned}
\end{equation}
\end{lemma}

\begin{proof}
By the definition of $\psi_{j-b}$,
\[
\begin{aligned}
\psi_{j-b}(u/r_b,v/r_b)
={}&[\omega_1(u/r_j)-\omega_1(Ku/r_j)]\omega_1(v/r_j)\\
&+\omega_1(Ku/r_j)
[\omega_1(v/r_j)-\omega_1(Kv/r_j)].
\end{aligned}
\]
Interchanging $\zeta_3$ and $\zeta_4$ in the second term,
it suffices to consider the multiplier $A(u/r_j)B(v/r_j)$,
where
\[
A(z)=[\omega_1(z)-\omega_1(Kz)]a(r_jz/r_b)
\]
and $B(z)$ is either $\omega_1(z)a(r_jz/r_b)$ or
$\omega_1(Kz)a(r_jz/r_b)$.

Since $A$ is supported in $\{K^{-1}\le|z|\le2\}$,
the derivative bounds for $a$ give
\[
\|\widehat A\|_1\lesssim(r_b/r_j)^2.
\]
Moreover, since $a,a',a''\in L^2(\mathbb R)$,
both $\widehat a$ and $\widehat{a'}$ belong to $L^1(\mathbb R)$.
By scaling and convolution,
\[
\|\widehat B\|_1\lesssim1,\qquad
\|\widehat{B'}\|_1\lesssim r_j/r_b.
\]

\emph{Restricting the Fourier supports.}
Define
\[
\widehat H_k(\xi,\eta)
=\omega_1\left(\frac{\eta-\xi^2}{r_j^2}\right)
\widehat f_{j,k}(\xi,\eta),
\qquad H=\sum_k H_k.
\]
In particular, $\widehat H_k$ is supported in
$|\eta-\xi^2|\le2r_j^2$.

Under the change of coordinates
\[
x=\frac{\xi-c_{j,k}}{r_j},\qquad
y=\frac{\eta-2c_{j,k}\xi+c_{j,k}^2}{r_j^2},
\]
the multiplier defining $H_k$, restricted to the support
of $\widehat f_{j,k}$, agrees with
$\chi(x)\omega_1(y-x^2)$.
Since this is a fixed smooth compactly supported function,
the corresponding convolution kernels have uniformly
bounded $L^1$ norms. By \eqref{s:normal-amplitudes},
\[
\|H_k\|_\infty+r_j^{-2}\|NH_k\|_\infty
\lesssim\lambda.
\]
Also, by Plancherel,
\[
\begin{aligned}
\|f_{j,k}-H_k\|_2
&\lesssim r_j^{-2}\|Nf_{j,k}\|_2,\\
\|N(f_{j,k}-H_k)\|_2
&\lesssim\|Nf_{j,k}\|_2.
\end{aligned}
\]
Recall from \eqref{s:positive-partition} that
\[
\sum_k\|Nf_{j,k}\|_2^2
\le\|Nh_{j-1}\|_2^2.
\]

We first establish
\begin{equation}\label{sv:pair-truncation}
\|P_{r_j}(|h_{j-1}|^2-|H|^2)\|_2
\lesssim\lambda r_j^{-2}\|Nh_{j-1}\|_2.
\end{equation}
Expanding
\[
|h_{j-1}|^2-|H|^2
=(h_{j-1}-H)\overline{h_{j-1}}
+H\overline{(h_{j-1}-H)},
\]
we see that after applying $P_{r_j}$, only products
of pieces whose indices differ by $O(1)$ contribute.

Fix such an index difference $\ell$ and consider
$z_k=(f_{j,k}-H_k)\overline{w_{k+\ell}}$, where
$w_{k+\ell}$ is either $f_{j,k+\ell}$ or $H_{k+\ell}$.
Using the identity
\[
(D_t-2cD_x)(f\overline g)
=(\mathcal N_cf)\overline g
-f\overline{\mathcal N_cg},
\]
together with \eqref{s:normal-identities}, Bernstein's
inequality, and the preceding estimates, we obtain
\[
\|z_k\|_2+
r_j^{-2}\|(D_t-2c_{j,k}D_x)z_k\|_2
\lesssim\lambda r_j^{-2}\|Nf_{j,k}\|_2.
\]

Since $c_{j,k}=(k+1/2)r_j$, for $r_j/K\le|\xi|\le2r_j$
we have
\[
\sum_k\left(
1+\frac{|\eta-2c_{j,k}\xi|^2}{r_j^4}
\right)^{-1}\lesssim1.
\]
Thus Cauchy--Schwarz in $k$ and Plancherel give
\[
\begin{aligned}
\left\|P_{r_j}\left(\sum_k z_k\right)\right\|_2^2
&\lesssim\sum_k\left(
\|z_k\|_2^2+
r_j^{-4}\|(D_t-2c_{j,k}D_x)z_k\|_2^2
\right)\\
&\lesssim\lambda^2r_j^{-4}\|Nh_{j-1}\|_2^2.
\end{aligned}
\]
Summing over the finitely many possible $\ell$, and using
that $P_{r_j}$ commutes with complex conjugation, proves
\eqref{sv:pair-truncation}.

Write $g=N^2v_b$ for the remainder of the proof and define
\[
\widehat g_k(\xi,\eta)
=\chi((\xi-c_{j,k})/r_j)\widehat g(\xi,\eta).
\]
Then $\sum_k\|g_k\|_2^2\lesssim\|g\|_2^2$.

When the third input is $f_{j,k}$, the support of $A$
allows us to replace $g$ by $g_k$.
Moreover, the supports of $A$ and $B$ force the second
and fourth piece indices to differ from $k$ by $O(1)$.
Thus, by \eqref{ele2} and Cauchy--Schwarz in the piece
indices, replacing the second and fourth inputs in
\[
\mathcal I[A(u/r_j)B(v/r_j)]
(g,h_{j-1},h_{j-1},h_{j-1})
\]
by $H$ gives an error bounded by
\[
\begin{aligned}
&\|\widehat A\|_1\|\widehat B\|_1
\lambda^2\|g\|_2
\left(\sum_k\|f_{j,k}-H_k\|_2^2\right)^{1/2}\\
&\qquad\lesssim
(r_b/r_j)^2\lambda^2r_j^{-2}
\|g\|_2\|Nh_{j-1}\|_2.
\end{aligned}
\]

\emph{Recovering the frequency of the second input.}
Set $\zeta=(\xi,\eta)=\zeta_2-\zeta_4$, so that
$\xi=-u$ and $v=\xi_3-\xi_2$. Since
\[
\eta=(\xi_2+\xi_4)\xi+\nu_2-\nu_4,
\]
we obtain
\begin{equation}\label{sv:pair-recovery}
\xi_2=\frac{\eta/\xi+\xi}{2}
-\frac{\nu_2-\nu_4}{2\xi}.
\end{equation}
Write
\[
\xi_*=\frac{\eta/\xi+\xi}{2},\qquad
d=\frac{\nu_2-\nu_4}{2\xi}.
\]
Since the second and fourth inputs are now $H$,
we have $|d|\lesssim r_j$ on the support of $A$.

We first replace $B((\xi_3-\xi_2)/r_j)$ by
$B((\xi_3-\xi_*)/r_j)$.
The multiplier now depends on $\zeta_2,\zeta_4$ only
through their difference. Integrating in $\zeta_2$
and using the evenness of $A$ gives
\[
\begin{aligned}
\iint &A(\xi/r_j)B((\xi_3-\xi_*)/r_j)
\widehat{|H|^2}(\zeta)\\
&\times\widehat g(\zeta_3-\zeta)
\overline{\widehat h_{j-1}(\zeta_3)}
\,d\zeta_3\,d\zeta.
\end{aligned}
\]

Decompose $h_{j-1}=\sum_k f_{j,k}$.
On the support of the corresponding integrand,
\[
|\xi_*-c_{j,k}|\le4r_j,\qquad
|\xi_1-c_{j,k}|\le4r_j.
\]
We may therefore replace $g$ by $g_k$ and insert
$\beta_k(\zeta)=\chi((\xi_*-c_{j,k})/r_j)$.
Note that $\sum_k|\beta_k(\zeta)|^2\lesssim1$.

By Fourier inversion,
\[
B((\xi_3-\xi_*)/r_j)
=\int\widehat B(y)e(y\xi_3/r_j)e(-y\xi_*/r_j)\,dy.
\]
The first exponential translates $f_{j,k}$ in the
$x$ variable, while the second is a multiplier of
modulus one acting on $\widehat{|H|^2}$.
Since $A(\xi/r_j)$ is supported in
$r_j/K\le|\xi|\le2r_j$, Plancherel and
\eqref{s:normal-amplitudes} bound the integral by
\[
\begin{aligned}
&\|A\|_\infty\|\widehat B\|_1\lambda
\sum_k\|g_k\|_2
\|\beta_k\widehat{P_{r_j}(|H|^2)}\|_2\\
&\qquad\lesssim
(r_b/r_j)^2\lambda\|g\|_2
\|P_{r_j}(|H|^2)\|_2,
\end{aligned}
\]
where the last inequality follows from Cauchy--Schwarz
and the bounded overlap of the cutoffs.

\emph{Estimating the error.}
By Taylor's formula,
\[
\begin{aligned}
&B((\xi_3-\xi_2)/r_j)-B((\xi_3-\xi_*)/r_j)\\
&\qquad=
\frac{\nu_2-\nu_4}{2\xi r_j}
\int_0^1 B'((\xi_3-\xi_*+\tau d)/r_j)\,d\tau.
\end{aligned}
\]
Since $|d|\lesssim r_j$, both multipliers on the left
vanish unless $|\xi_3-\xi_2|\lesssim r_j$.
We may therefore discard all piece configurations
with sufficiently large relative indices.

Furthermore,
\[
\xi_3-\xi_*+\tau d
=\xi_3-\frac{\tau}{2}(\xi_2+\xi_4)
-\frac{\xi}{2}-\frac{(1-\tau)\eta}{2\xi}.
\]
By Fourier inversion of $B'$, the first three
frequency terms give translations of the individual
inputs, while the remaining multiplier depends only
on $\zeta_2-\zeta_4$.

The factor $\nu_2-\nu_4$ replaces either the second
or fourth input by its derivative under $N$.
For a piece configuration with third, second, and
fourth indices $k,k',k''$, respectively, we use
Plancherel on the products of the first and third
inputs and of the second and fourth inputs.
Since $|\xi|\ge r_j/K$, the resulting bound is
\[
\frac{\|A\|_\infty\|\widehat{B'}\|_1}{r_j^2}
\lambda^2\|g_k\|_2
\bigl(\|NH_{k'}\|_2+\|NH_{k''}\|_2\bigr).
\]
Here the differentiated input and $g_k$ are estimated
in $L^2$, and the other two inputs in $L^\infty$.

Since $|k-k'|,|k-k''|\lesssim1$, summing over the
piece indices and applying Cauchy--Schwarz gives
\[
\begin{aligned}
&\frac{\|A\|_\infty\|\widehat{B'}\|_1}{r_j^2}
\lambda^2\|g\|_2
\left(\sum_k\|NH_k\|_2^2\right)^{1/2}\\
&\qquad\lesssim
\frac{r_b}{r_j}\lambda^2r_j^{-2}
\|g\|_2\|Nh_{j-1}\|_2.
\end{aligned}
\]
We used $\|A\|_\infty\lesssim(r_b/r_j)^2$,
$\|\widehat{B'}\|_1\lesssim r_j/r_b$, and
\eqref{s:positive-partition}.

Combining the preceding estimates with
\eqref{sv:pair-truncation}, and recalling that
$r_b/r_j<1$ and $g=N^2v_b$, proves
\eqref{sv:cubic-estimate}.
\end{proof}

\subsection{Summing over scales}
\label{sv:proof-variance}

\begin{proof}[Proof of Theorem~\ref{thm:s-variance}]
We first prove \eqref{sv:L-bound}.

\emph{Estimation of $L_{b,0}$.}
Recall that $\nu_1+\nu_2-\nu_3-\nu_4=-2uv$.
In the Fourier integral defining $L_{b,0}$, we substitute
\[
\frac{\nu_1^2}{r_b^4}
=
\left(
-\frac{\nu_2}{r_b^2}
+\frac{\nu_3}{r_b^2}
+\frac{\nu_4}{r_b^2}
-\frac{2uv}{r_b^2}
\right)^2.
\]
Expanding the right-hand side, all applications of $N$
now fall on the three copies of $h_{b-1}$.
Since $\psi_0(u/r_b,v/r_b)$ is supported in
$|u|,|v|\le2r_b$, the resulting multipliers are fixed
smooth compactly supported functions of $(u/r_b,v/r_b)$.
Moreover, only bounded relative piece indices contribute.
Applying \eqref{ele}, \eqref{s:normal-amplitudes}, and
\eqref{s:piece-budgets} gives
\[
|L_{b,0}|
\lesssim\lambda^3\sum_k\|v_{b,k}\|_1
\lesssim\lambda^2V_b.
\]
Thus, by \eqref{s:energy-budget},
\[
\sum_{b=1}^J|L_{b,0}|\lesssim\lambda^2E.
\]

\emph{Replacing $h_{b-1}$ by $h_{j-1}$.}
For $m\ge1$, the estimate \eqref{sv:elementary} gains
an additional factor $K^{-m}$ when its multiplier is
replaced by
\[
\psi_m(u/r_b,v/r_b)a(u/r_b)a(v/r_b).
\]
Indeed, in the proof of \eqref{sv:elementary}, replace
$n_{d,e}(x,y)$ by
$\psi_m(x-d,y-e)n_{d,e}(x,y)$.
The same Fourier $L^1$ bound holds, but now only indices
satisfying $1+\max(|d|,|e|)\gtrsim K^m$ contribute.
Since
\[
\sum_{\substack{d,e\in\mathbb Z\\
1+\max(|d|,|e|)\gtrsim K^m}}
\frac{1}{(1+|d|)^2(1+|e|)^2}
\lesssim K^{-m},
\]
we obtain the claimed additional factor.

Set $j=b+m$. When $j\le J$, let $\widetilde L_{b,m}$
be obtained from $L_{b,m}$ by replacing the three copies
of $h_{b-1}$ by $h_{j-1}$. Since
\[
h_{b-1}-h_{j-1}=\sum_{\ell=b}^{j-1}v_\ell,
\]
the difference $L_{b,m}-\widetilde L_{b,m}$ expands into
terms containing both $N^2v_b$ and $v_\ell$.

To apply \eqref{sv:elementary}, decompose the inputs
using the multipliers $Q_{r_b,k}$. For $i\ge b$,
\[
\sup_k
\|\mathcal F^{-1}(Q_{r_b,k}\widehat h_{i-1})\|_\infty
\lesssim\lambda.
\]
Indeed, each $Q_{r_b,k}$ intersects the Fourier supports
of only $O(1)$ of the functions $f_{i,k'}$, since
$r_i\ge r_b$. The estimate follows from
\eqref{s:normal-amplitudes} and the uniform $L^1$ bounds
for the inverse Fourier transforms of $Q_{r_b,k}$.

Applying \eqref{sv:elementary} with the additional factor
$K^{-m}$, and putting $N^2v_b$ and $v_\ell$ in $L^2$,
we obtain by \eqref{s:removed-normal}
\[
\begin{aligned}
|L_{b,m}-\widetilde L_{b,m}|
&\lesssim\lambda^2K^{-m}r_b^{-4}
\|N^2v_b\|_2\sum_{\ell=b}^{j-1}\|v_\ell\|_2\\
&\lesssim\lambda^2K^{-m}\sqrt{V_b}
\sum_{\ell=b}^{j-1}\sqrt{V_\ell}.
\end{aligned}
\]
Here the square sums of the $L^2$ norms of the pieces
are bounded by the corresponding global $L^2$ norms
by the positivity of $Q_{r_b,k}$ and
\eqref{s:positive-partition}.

By Cauchy--Schwarz and \eqref{s:energy-budget},
\[
\sum_{b=1}^{J-m}\sqrt{V_b}
\sum_{\ell=b}^{b+m-1}\sqrt{V_\ell}
\le mE.
\]
Consequently,
\[
\sum_{m\ge1}\sum_{b=1}^{J-m}
|L_{b,m}-\widetilde L_{b,m}|
\lesssim\lambda^2E\sum_{m\ge1}mK^{-m}
\lesssim\lambda^2E.
\]

For $b+m>J$, we apply the same estimate directly to
$L_{b,m}$, putting $N^2v_b$ and one copy of $h_{b-1}$
in $L^2$. This gives
\[
|L_{b,m}|\lesssim
\lambda^2K^{-m}\sqrt{V_b}\sqrt E.
\]
Summing and applying Cauchy--Schwarz gives
\[
\begin{aligned}
\sum_{b=1}^J\sum_{m>J-b}|L_{b,m}|
&\lesssim\lambda^2\sqrt E
\sum_{b=1}^JK^{-(J-b)}\sqrt{V_b}\\
&\lesssim\lambda^2E.
\end{aligned}
\]

\emph{Application of Lemma~\ref{sv:cubic}.}
Since $w$ in \eqref{sv:variance-weight} is bounded below
by a positive constant on $\{K^{-1}\le|z|\le2\}$,
Plancherel gives
\begin{equation}\label{sv:pair-energy}
\sum_{j=1}^J
\|P_{r_j}(|h_{j-1}|^2)\|_2^2
\lesssim\mathcal V.
\end{equation}
By \eqref{sv:cubic-estimate} and \eqref{s:removed-normal},
for $j=b+m\le J$ and $m\ge1$ we have
\[
\begin{aligned}
|\widetilde L_{b,m}|
\lesssim K^{-m}\sqrt{V_b}
\big(&\lambda\|P_{r_j}(|h_{j-1}|^2)\|_2\\
&+\lambda^2r_j^{-2}\|Nh_{j-1}\|_2\big).
\end{aligned}
\]
For each fixed $m$, Cauchy--Schwarz,
\eqref{s:energy-budget}, \eqref{sv:pair-energy}, and
\eqref{s:normal-square-global} give
\[
\sum_{b=1}^{J-m}|\widetilde L_{b,m}|
\lesssim K^{-m}
\left(\lambda\sqrt E\sqrt{\mathcal V}+\lambda^2E\right).
\]
Summing over $m\ge1$ and combining the preceding estimates
proves \eqref{sv:L-bound}. Together with
\eqref{sv:linearization}, this gives
\begin{equation}\label{sv:total-defect}
\sum_{b=1}^J
|\mathcal E_{r_b}(h_{b-1})-\mathcal E_{r_b}(h_b)|
\lesssim\lambda^2E+\lambda\sqrt E\sqrt{\mathcal V}.
\end{equation}

\emph{The endpoint terms.}
We finally prove
\begin{equation}\label{sv:endpoint-defects}
|\mathcal E_{r_0}(h_0)|+|\mathcal E_{r_J}(h_J)|
\lesssim\lambda^2E.
\end{equation}
At scale $r_0=\delta$, decompose $h_0=\sum_k w_k$ by
$\widehat w_k=Q_{r_0,k}\widehat h_0$.
By \eqref{s:pruning-inputs}, each multiplier intersects
only $O(1)$ original caps. Hence
\[
\sup_k\|w_k\|_\infty\lesssim\lambda,\qquad
\sum_k\|N^qw_k\|_2^2\lesssim\delta^{4q}E,
\quad q=0,1,2,
\]
where the second estimate follows from Plancherel
and \eqref{E}.

At scale $r_J$, use $h_J=\sum_k g_{J,k}$.
By \eqref{s:normal-amplitudes},
$\sup_k\|g_{J,k}\|_\infty\lesssim\lambda$.
Moreover, since $g_{J,k}=f_{J,k}-v_{J,k}$,
\[
\begin{aligned}
\sum_k\|N^qg_{J,k}\|_2^2
&\lesssim\|N^qh_{J-1}\|_2^2+r_J^{4q}V_J\\
&\lesssim r_J^{4q}E,\qquad q=0,1,2,
\end{aligned}
\]
by \eqref{s:positive-partition},
\eqref{s:removed-normal}, and
\eqref{s:normal-square-global}.
For $q=0$, we use the $L^2$ contraction under pruning.

For both endpoint terms, expand the square in
\eqref{sv:defect-multiplier} and apply
\eqref{sv:elementary}, putting every differentiated
input in $L^2$. If only one input is differentiated,
put one additional input in $L^2$. The two remaining
inputs are bounded in $L^\infty$ piecewise.
Since the total derivative order is two, the resulting
factor $r^4$ cancels the denominator in
\eqref{sv:defect-multiplier}. This proves
\eqref{sv:endpoint-defects}.

Finally, using $Q_{r_0}(h_0)\ge0$,
\eqref{sv:Q-changes}, \eqref{s:energy-budget},
\eqref{sv:total-defect}, and \eqref{sv:endpoint-defects}
in \eqref{sv:variance-telescope}, we obtain
\[
\mathcal V
\lesssim\lambda^2E+\lambda\sqrt E\sqrt{\mathcal V}.
\]
Young's inequality gives $\mathcal V\lesssim\lambda^2E$,
completing the proof.
\end{proof}

\subsection{The maximal estimate}

Let $\chi=\widehat\kappa$, where $\kappa=W_1*|\check\rho|^2$ is the
kernel introduced after \eqref{s:local-density}. Then
\[
 H_r(h)=\chi(D_x/r,D_t/r)|h|^2.
\]
The function $\chi$ is compactly supported, even, and $C^2$, with
$\chi(0)=1$. The variance controls products by their first Fourier
coordinate, whereas this multiplier depends on both coordinates.
We therefore use the variance where $|\eta|\lesssim|\xi|$.
On the complementary region, differentiation along each tangent
direction gives a direct summable bound.

Recall that $C_j=H_{r_j}(h_{j-1})-H_{r_j}(h_j)\ge0$ and
\[
 M_0=H_{r_0}(h_0),\qquad
 M_j=H_{r_j}(h_j)+\sum_{b\le j}C_b.
\]
Define $d_j(\xi,\eta)=\chi(\xi/r_j,\eta/r_j)-\chi(K\xi/r_j,K\eta/r_j)$.
The increments of $M_j$ satisfy
\begin{equation}\label{sv:density-increments}
 M_k-M_0=\sum_{j=1}^k d_j(D)|h_{j-1}|^2.
\end{equation}

\begin{theorem}[Maximal estimate]\label{thm:s-maximal}
The functions $M_j$ satisfy
\[
 \left\|\sup_{0\le j\le J}|M_j-M_0|\right\|_2^2
 \le C_K\lambda^2E.
\]
\end{theorem}

\begin{proof}
To pass from the square sum in $\mathcal V$ to a maximal partial
sum, we use the following consequence of the one-dimensional
Hardy--Littlewood maximal theorem. If $g_j\in L^2(\mathbb R^2)$ and
$\widehat g_j$ is supported in $c r_j\le|\xi|\le C r_j$, then
\begin{equation}\label{sv:annular-maximal}
 \left\|\sup_k\left|\sum_{j\le k}g_j\right|\right\|_2
 \lesssim_{K,c,C}\left(\sum_j\|g_j\|_2^2\right)^{1/2}.
\end{equation}
Choose an integer $q$ so that the annuli in one residue class modulo $q$
have gaps. Multiplying the Fourier transform of the full sum by a smooth function
that equals one below a gap and zero above it gives the corresponding
partial sum. Its kernel has an integrable
decreasing majorant after dilation, so the supremum is bounded by the
Hardy--Littlewood maximal function in $x$ of that full sum. The
$L^2$ maximal theorem, integration in the other coordinate, and Plancherel
for disjoint annuli prove the estimate for one class. Add the finitely
many classes. The second Fourier coordinate is unrestricted, and the
constant is unchanged by a common dilation of all annuli.

Choose $A$ such that all input frequencies satisfy $|\xi|\le A$.
Take a fixed $M>8A+8$, and split the output frequencies with a bounded
smooth function $\gamma$, depending only on the direction of $(\xi,\eta)$: it equals one for $|\eta|\le M|\xi|$ and zero
for $|\eta|\ge2M|\xi|$. Its value at the origin is immaterial. Write the
increments in \eqref{sv:density-increments} as their cone and complementary
parts.

\emph{The cone contribution.}
On the support of $\gamma$, $|(\xi,\eta)|\lesssim_M|\xi|$. Evenness and $C^2$ regularity give
$|d_j(\xi,\eta)|\lesssim_K |\xi/r_j|^2$ near zero. Compact support gives
$d_j=0$ for $|\xi|\gtrsim r_j$. Decompose the cone part into annuli in the first Fourier coordinate
 $|\xi|\asymp K^\ell r_j$. Since $w(z)\asymp_K z^2$ near zero,
\[
 \frac{|\gamma(\xi,\eta)d_j(\xi,\eta)|^2}{w(\xi/r_j)}
 \lesssim_K K^{2\ell}\qquad(\ell<0),
\]
after changing the constant for finitely many offsets. There are only
finitely many nonzero offsets $\ell\ge0$, and the ratio is bounded there.
If $D_{j,\ell}$ denotes the corresponding increment, Plancherel gives
\[
 \sum_j\|D_{j,\ell}\|_2^2
 \lesssim_K K^{2\ell}\mathcal V\quad(\ell<0).
\]
Apply \eqref{sv:annular-maximal} for each offset and sum $K^\ell$.
Thus the $L^2$ norm of the largest partial sum involving $\gamma d_j$
is at most $C_K\sqrt{\mathcal V}$.

\emph{The complementary contribution.}
Here $|\eta-2c\xi|$ is large for every piece center $c$.
Dividing by this symbol allows us to use the tangent derivative
amplitudes in \eqref{s:normal-amplitudes}.
Fix $j$, put $r=r_j$, and set
$m_j=(1-\gamma)d_j$. Since $\chi$ is even and $C^2$, its first
derivatives vanish at zero. Thus $m_j$ is supported in
$|(\xi,\eta)|\lesssim r$ and satisfies
$|m_j(\xi,\eta)|\lesssim_K r^{-2}|(\xi,\eta)|^2$.
Every active center satisfies $|c_{j,k}|\le A+2$.
The choice of $M$ therefore gives
$|\eta-2c_{j,k}\xi|\gtrsim |(\xi,\eta)|$ on this support. Hence
\[
 \left\|\frac{m_j(\xi,\eta)}{\eta-2c_{j,k}\xi}\right\|_\infty
 \lesssim_K r^{-1},
\]
where the quotient is set to zero wherever $m_j=0$.

Write $h_{j-1}=\sum_k f_{j,k}$ as in \eqref{s:positive-partition}.
The output condition $|\xi|\lesssim r$ allows only $|k-l|\lesssim1$
in $m_j(D)(f_{j,k}\overline{f_{j,l}})$.
For these pairs, \eqref{s:normal-amplitudes}, Bernstein's inequality,
and $\mathcal N_{c_{j,k}}=N+(D_x-c_{j,k})^2$ give
\[
 \|\mathcal N_{c_{j,k}}f_{j,k}\|_\infty
 +\|\mathcal N_{c_{j,k}}f_{j,l}\|_\infty
 \lesssim_K\lambda r^2.
\]
Using the product identity
\[
 (D_t-2cD_x)(f\overline g)
 =(\mathcal N_cf)\overline g-f\,\overline{\mathcal N_cg},
\]
Plancherel and H\"older therefore yield
\[
 \|m_j(D)(f_{j,k}\overline{f_{j,l}})\|_2
 \lesssim_K\lambda r
       \bigl(\|f_{j,k}\|_2+\|f_{j,l}\|_2\bigr).
\]
There are $O(r^{-1})$ active indices $k$, and each has only $O(1)$
partners $l$. Summing and applying Cauchy--Schwarz and
\eqref{s:positive-partition}, we obtain
\begin{equation}\label{sv:off-cone-sum}
 \|m_j(D)|h_{j-1}|^2\|_2
 \lesssim_K\lambda r_j^{1/2}
        \left(\sum_k\|f_{j,k}\|_2^2\right)^{1/2}
 \le C_K\lambda r_j^{1/2}\|h_{j-1}\|_2.
\end{equation}
Since $\|h_{j-1}\|_2\le\sqrt E$ and the $r_j$ form a geometric sequence
ending at most at one, the triangle inequality gives
\[
 \left\|\sup_k\left|\sum_{j\le k}m_j(D)|h_{j-1}|^2\right|\right\|_2
 \le\sum_j\|m_j(D)|h_{j-1}|^2\|_2
 \lesssim_K\lambda\sqrt E\sum_jr_j^{1/2}
 \lesssim_K\lambda\sqrt E.
\]
Combining this with the cone estimate and
Theorem~\ref{thm:s-variance} proves the result.
\end{proof}

\section{Interpolation}
\label{s:interpolation}

We can now close the proof by interpolation.

\subsection{A restricted weak interpolation lemma}

\begin{lemma}\label{si:interpolation-lemma}
Let $(\Omega,\mu)$ be a measure space and let $T$ be a linear
operator from $L^2(\mu)$ to $L^2(\R^2)$. Suppose that
\[
\|Tu\|_2\le C_2\|u\|_{L^2(\mu)},
\qquad
\|Tu\|_{6,\infty}\le C_6\mu(B)^{1/6}
\quad\text{whenever }|u|\le\mathbf1_B,
\]
where the second estimate is required for all measurable sets
$B$ of finite measure. Then, for $2<p<6$,
\begin{equation}\label{si:abstract-Lp}
\|Tu\|_p\le C_{p,C_2,C_6}\|u\|_{L^p(\mu)}.
\end{equation}
Moreover, for $4\le p<6$,
\begin{equation}\label{si:quantitative-Lp}
\|Tu\|_p
\le C_{C_2,C_6}(6-p)^{-6/p}\|u\|_{L^p(\mu)},
\end{equation}
where $C_{C_2,C_6}$ is independent of $p$.
These estimates initially hold on $L^2(\mu)\cap L^p(\mu)$
and define a bounded extension to $L^p(\mu)$.
\end{lemma}

\begin{proof}
It suffices to consider a bounded simple function $u$ of finite
measure support. Let $m(t)=\mu\{|u|>t\}$, and define
$\operatorname{sgn}(u)=u/|u|$ where $u\ne0$, with value zero
elsewhere. At an output level $\alpha>0$, split $u$ into its
parts on $\{|u|>\alpha\}$ and $\{|u|\le\alpha\}$.
The first part is estimated in $L^2$. For the second, use
the identity
\[
u\mathbf1_{\{|u|\le\alpha\}}
=\int_0^\alpha\operatorname{sgn}(u)
\mathbf1_{\{t<|u|\le\alpha\}}\,dt.
\]
The equivalent weak-space norm in \eqref{eq:s-weak-norm}
satisfies the triangle inequality. Applying the restricted
weak estimate inside this integral therefore bounds its image
in weak $L^6$ by
$C\int_0^\alpha m(t)^{1/6}\,dt$.
Chebyshev's inequality gives
\begin{equation}\label{si:distribution}
|\{|Tu|>2\alpha\}|
\lesssim
\alpha^{-2}\int_{\{|u|>\alpha\}}|u|^2\,d\mu
+\alpha^{-6}
\left(\int_0^\alpha m(t)^{1/6}\,dt\right)^6.
\end{equation}

To recover the $L^p$ norm, integrate
\eqref{si:distribution} against $\alpha^{p-1}d\alpha$.
Fubini bounds the first term by
$(p-2)^{-1}\|u\|_{L^p(\mu)}^p$.
For the second, substitute $t=\alpha s$ and apply
Minkowski's inequality:
\begin{align*}
&\left[
\int_0^\infty\alpha^{p-7}
\left(\int_0^\alpha m(t)^{1/6}\,dt\right)^6d\alpha
\right]^{1/6}\\
&\qquad\le
\left(\int_0^1s^{-p/6}\,ds\right)
\left[\int_0^\infty t^{p-1}m(t)\,dt\right]^{1/6}.
\end{align*}
Since
\[
\int_0^1s^{-p/6}\,ds=\frac6{6-p},
\qquad
\int_0^\infty t^{p-1}m(t)\,dt
=\frac1p\|u\|_{L^p(\mu)}^p,
\]
we obtain
\[
\|Tu\|_p^p
\lesssim_{C_2,C_6}
\left(\frac1{p-2}+\frac1{(6-p)^6}\right)
\|u\|_{L^p(\mu)}^p.
\]
This proves \eqref{si:abstract-Lp}. For $4\le p<6$,
the same estimate gives \eqref{si:quantitative-Lp},
with a constant independent of $p$.
Approximation by bounded simple functions of finite measure
support gives the extension.
\end{proof}

\subsection{The weighted operator}

We now apply the interpolation lemma and prove the main
result of the paper.

\begin{proof}[Proof of Theorem~\ref{thm:decoupling}]
We first define operators $P_\theta$ that fix $f_\theta$
and send arbitrary functions to functions with the required
Fourier supports.
Choose $\varphi,\psi\in C_c^\infty(\R)$ with values in $[0,1]$,
such that $\varphi=1$ on $[-L,L]$ and is supported in
$[-2L,2L]$, while $\psi=1$ on
$[-(A_0+L^2),A_0+L^2]$ and is supported in twice that interval.
For $u\in L^2(\R^2)$ and $\theta\in\Theta$, define
\[
\widehat{P_\theta u}(\xi,\eta)
=
\varphi\left(\frac{\xi-c_\theta}{\delta}\right)
\psi\left(
\frac{\eta-2c_\theta\xi+c_\theta^2}{\delta^2}
\right)
\widehat u(\xi,\eta).
\]
The identity
\[
\eta-2c_\theta\xi+c_\theta^2
=(\eta-\xi^2)+(\xi-c_\theta)^2
\]
shows that $P_\theta f_\theta=f_\theta$.
The output supports belong to
$\mathcal C_{2L,\,2A_0+6L^2}(\delta)$ and overlap boundedly.
An affine change of variables gives a uniform $L^1$ bound
for the convolution kernels of $P_\theta$.

Fix positive weights $a_\theta$ with
$\sum_\theta a_\theta^2=1$.
On $\Omega=\Theta\times\R^2$, define a measure $\mu_a$
and an operator $T_a$ by
\begin{equation}\label{si:operator}
d\mu_a(\theta,X)=a_\theta^2\,dX,
\qquad
T_a u=\sum_\theta a_\theta P_\theta u_\theta,
\qquad
u_\theta(X)=u(\theta,X).
\end{equation}
Bounded Fourier overlap and Plancherel give
\begin{equation}\label{si:L2}
\|T_a u\|_2\lesssim\|u\|_{L^2(\mu_a)}.
\end{equation}

We next verify the restricted weak estimate uniformly
in the weights. Let $B\subset\Omega$ have finite measure,
write $B_\theta=\{X:(\theta,X)\in B\}$, and suppose that
$|u|\le\mathbf1_B$. Set
$g_\theta=a_\theta P_\theta u_\theta$.
The kernel bounds imply
\[
\sum_\theta\|g_\theta\|_\infty^2
\lesssim\sum_\theta a_\theta^2=1,
\]
while the $L^2$ bounds imply
\[
\sum_\theta\|g_\theta\|_2^2
\lesssim\sum_\theta a_\theta^2|B_\theta|
=\mu_a(B).
\]
Theorem~\ref{thm:mixed}, applied to the enlarged cap class,
yields
\begin{equation}\label{si:restricted}
\|T_a u\|_{6,\infty}\lesssim\mu_a(B)^{1/6}.
\end{equation}

To justify this application for nonsmooth inputs, first
truncate each $u_\theta$ to a ball and convolve with a
nonnegative smooth compactly supported approximate identity.
The approximants have supremum at most one, do not increase
the $L^2$ norms, and converge in $L^2$.
After application of $P_\theta$ they are Schwartz and have
the same fixed output supports.
Apply Theorem~\ref{thm:mixed} to these approximants,
pass to an almost-everywhere convergent subsequence of
their sums, and use Fatou's inequality for level sets.
This proves \eqref{si:restricted} in the required generality.

Lemma~\ref{si:interpolation-lemma} now gives
\begin{equation}\label{si:Lp}
\|T_a u\|_p\lesssim_p\|u\|_{L^p(\mu_a)},
\qquad 2<p<6,
\end{equation}
with a constant independent of $a$ and $\delta$.

For the endpoint, the uniform kernel bounds and
$\sum_\theta a_\theta^2=1$ give
\[
\begin{aligned}
\|T_a u\|_\infty
&\lesssim\sum_\theta a_\theta\|u_\theta\|_\infty\\
&\le(\#\Theta)^{1/2}\|u\|_{L^\infty(\mu_a)}\\
&\lesssim\delta^{-1/2}\|u\|_{L^\infty(\mu_a)}.
\end{aligned}
\]
Here $\#\Theta\le1+\delta^{-1}$, since the centers are
$\delta$-separated in $[0,1]$.
For every $4\le q<6$, interpolating this estimate with
\eqref{si:quantitative-Lp} by the Riesz--Thorin theorem gives
\[
\begin{aligned}
\|T_a u\|_6
&\lesssim
\bigl((6-q)^{-6/q}\bigr)^{q/6}
\bigl(\delta^{-1/2}\bigr)^{1-q/6}
\|u\|_{L^6(\mu_a)}\\
&=(6-q)^{-1}\delta^{-(6-q)/12}
\|u\|_{L^6(\mu_a)}.
\end{aligned}
\]
The implicit constant is independent of $q$, $a$, and $\delta$.
For $0<\delta\le1/2$, choose
\[
q=6-\frac1{\log\delta^{-1}}.
\]
Then $4<q<6$ and $\delta^{-(6-q)/12}=e^{1/12}$.
We therefore obtain
\begin{equation}\label{si:L6}
\|T_a u\|_6
\lesssim\log\delta^{-1}\|u\|_{L^6(\mu_a)},
\end{equation}
with an implicit constant independent of $a$ and $\delta$.

It remains to choose the weights for the given family.
If all pieces vanish, the conclusion is immediate.
Otherwise omit zero pieces and, for $2<p\le6$, put
\[
A_p=\left(\sum_\theta\|f_\theta\|_p^2\right)^{1/2},
\qquad
a_\theta=\frac{\|f_\theta\|_p}{A_p},
\qquad
u_\theta=\frac{f_\theta}{a_\theta}.
\]
Then $A_p>0$, $\sum_\theta a_\theta^2=1$, $T_a u=F$,
and $\|u_\theta\|_p=A_p$ for every remaining label.
Therefore
\[
\|u\|_{L^p(\mu_a)}^p
=\sum_\theta a_\theta^2\|u_\theta\|_p^p
=A_p^p.
\]
Substitution into \eqref{si:Lp} proves
Theorem~\ref{thm:decoupling} for $2<p<6$.
For $p=6$, substitution into \eqref{si:L6} gives
\[
\left\|\sum_\theta f_\theta\right\|_6
\lesssim
\log\delta^{-1}
\left(\sum_\theta\|f_\theta\|_6^2\right)^{1/2}.
\]
For $p=2$, the theorem follows from Plancherel and the
bounded overlap of the supports in \eqref{s:cap-class}.
\end{proof}

\end{document}